\documentclass[letterpaper,10pt,reqno]{amsart}

\usepackage[portrait,margin=3cm]{geometry}
\usepackage{amsthm}
\usepackage{mathtools}
\usepackage{amsmath}
\mathtoolsset{showonlyrefs}
\usepackage{bbm}
\usepackage{enumitem}

\usepackage{xcolor}
\definecolor{MyDarkblue}{rgb}{0,0.08,0.50}
\definecolor{Brickred}{rgb}{0.65,0.08,0}
\usepackage{tikz}
\usetikzlibrary{positioning}

\usepackage{hyperref}
\hypersetup{
    colorlinks=true,
    linkcolor=MyDarkblue,
    citecolor=Brickred,
    filecolor=red,
    urlcolor=cyan
}

\usepackage{amssymb}

\newtheorem{theorem}{Theorem}[section]
\newtheorem{lemma}[theorem]{Lemma}
\newtheorem{proposition}[theorem]{Proposition}
\newtheorem{corollary}[theorem]{Corollary}
\newtheorem{algorithm}{Algorithm}
\newtheorem{remark}{Remark}

\theoremstyle{definition}
\newtheorem{definition}[theorem]{Definition}

\newcommand{\prob}{\mathbb{P}}
\newcommand{\E}{\mathbb{E}}
\newcommand{\eps}{\varepsilon}
\newcommand{\N}{\mathbb{N}}
\newcommand{\R}{\mathbb{R}}

\newcommand{\cC}{\mathcal{C}}
\newcommand{\cD}{\mathcal{D}}
\newcommand{\cM}{\mathcal{M}}
\newcommand{\cO}{\mathcal{O}}

\newcommand{\ind}{\mathbbm{1}}

\newcommand{\ensymboldremark}{\hfill$\blacktriangleleft$}

\numberwithin{equation}{section}

\title[MEC sizes of affine preferential attachment graphs]{Markov equivalence class sizes of affine preferential attachment graphs}
\author{Rafael Engel}
\address{University of Augsburg, Institute of Mathematics, D-86135 Augsburg, Germany}
\email{rafael.engel@uni-a.de}
\author{Dominik Schmid}
\address{University of Augsburg, Institute of Mathematics, D-86135 Augsburg, Germany}
\email{d.schmid@uni-a.de}
\date{\today} 

\begin{document}
	
\begin{abstract}
    In causal inference, directed acyclic graphs are generally only identified up to Markov equivalence. We study Markov equivalence class sizes for a family of random graphs generated by an affine preferential attachment mechanism. We show that all exponential moments of the Markov equivalence class size remain bounded for a uniform attachment mechanism. For preferential attachment, we establish a phase transition in the asymptotic order of the expected Markov equivalence class size.
\end{abstract}

\maketitle

\setcounter{tocdepth}{1}
\tableofcontents

\section{Introduction}

In causal inference, graphical models describe causal relationships between a given set of variables. The causal structure is often described by a labeled directed acyclic graph (DAG), where the vertices are given variables of interest and a directed edge from variable $X$ to variable $Y$ represents a direct cause-effect relationship between $X$ and $Y$. For a general introduction to graphical models, see~\cite{KF.2009.graphicmods,P.2009.CausModReason}. Using observational data alone, it is often only possible to determine the \emph{skeleton} of the DAG, i.e., the underlying undirected graph when forgetting the edge directions, and the edge orientations of certain $v$-shaped subgraphs, called $v$-structures. A \emph{$v$-structure} is a configuration of three vertices $a,b,c$ in a directed graph of the form \!\!\! \smash{\begin{tikzpicture}[baseline={([yshift=0.4ex]0,0)}] \node (a) at (-0.9,0.3) {$a$}; \node (b) at (0,0.1) {$c$}; \node (c) at (0.9,0.3) {$b$}; \draw[->] (a) -- (b); \draw[->] (c) -- (b); \end{tikzpicture}} \!\!\!, where there is no edge between $a$ and $b$. In general, having only access to the skeleton and $v$-structures is insufficient to uniquely determine a DAG. We refer to its \emph{Markov equivalence class} (MEC) as the set of all DAGs having the same skeleton and $v$-structures.

When the DAG can only be identified up to its MEC, the size of this class plays a central role in assessing how well the underlying causal structure can be recovered; see~\cite{WBL.2023.PolyAlgo}, which also constructs a polynomial-time algorithm for determining the MEC size. While the size of the MEC of a DAG on $n$ vertices can be as large as $n!$ -- for instance, when the skeleton is a clique~\cite{A.1997.EssGraph} -- it can also be as small as $1$, for example when every edge is part of a $v$-structure. A substantial body of work has focused on determining or approximating the size of the MEC for a given fixed DAG~\cite{A.1997.EssGraph,GP.2002.enum10,HJY.2015.RootedCC}, relying on earlier structural results on MECs~\cite{C.1995.structure,M.1995.MeekRules,PV.1990.SkeltVstruc}. The approaches building up on these results are predominantly combinatorial~\cite{RUW.2017.countimmoral,S.2003.countlabell} or algorithmic~\cite{GHT.2022.NewAlgo,HY.2016.CoreGraph,WBL.2023.PolyAlgo}, and treat the underlying graph as fixed. 
On the other hand, questions about the MEC size in case of random graphs have already been raised in~\cite{G.2006.count}, while partial theoretical answers were given only in recent years~\cite{JES.2025.lbErdRen,KSSU.2019.orderErdRen,SS.2022.uniDAG}. From a probabilistic perspective, this gives insights into the typical identifiability of causal structures under different graph assumptions. The aforementioned results focus on models based on the Erd\H{o}s--R\'enyi graph and, in particular, the uniform distribution over DAGs~\cite{SS.2022.uniDAG}. 
For dense Erd\H{o}s--R\'enyi graphs, two results show that the expected MEC size remains asymptotically bounded when \(p=1/2\). The first, due to Katz et al.~\cite{KSSU.2019.orderErdRen}, considers the model \(G^1(n,1/2)\), where acyclicity is ensured by choosing a uniformly random ordering of the vertices and orienting edges accordingly. Their approach relies on Meek's~\cite{M.1995.MeekRules} structural characterization of MECs. The second result from~\cite{SS.2022.uniDAG} treats the model \(G^2(n,1/2)\), where one samples directed edges and conditions on acyclicity, and uses the tower decomposition of a DAG to show super-polynomial tail bounds on the size of the MEC of \(G^2(n,1/2)\). Here, the tower decomposition of a DAG is the partition of its vertex set obtained by iteratively removing the sinks of the current graph. For sparse Erd\H{o}s--R\'enyi graphs with \(6/n\leq p= o(1/\log n)\), Jahn, Eberhardt, and Schulman show for \(G^2(n,p)\) and asymptotic exponential lower bound in \(p^{-1}\) on the expected MEC size~\cite{JES.2025.lbErdRen}. Their proof also uses the tower decomposition method from \cite{SS.2022.uniDAG}, together with a reversibility criterion for edges from~\cite{C.1995.structure}. Here, an edge is called reversible if reversing its orientation yields another DAG in the same MEC.

In the following, we focus on a different class of random graph models, which are particularly suited to model the behavior of real-world networks. In the preferential attachment model, the graph grows recursively and newly added vertices favor vertices that are already well connected. This reinforcement mechanism creates a heterogeneous degree structure in which, in general, a small number of vertices have very large degrees, while the majority of vertices have relatively small degrees. 
For linear preferential attachment, this results in a power-law degree distribution~\cite{H.2024.RanGra2}, a characteristic feature of scale-free graph models that are used to model real-world networks. Preferential attachment therefore provides a natural alternative to Erd\H{o}s--R\'enyi models when the underlying network is expected to exhibit strong degree heterogeneity. The goal of this paper is to determine the asymptotic behavior of MEC sizes for a general affine preferential attachment model, which contains both the random recursive DAGs (see e.g.~\cite{DL.1995.rrdags}), and linear preferential attachment (see e.g.~\cite[Chapter 8]{H.2016.RanGra1}), as special cases. Here, starting from the complete graph on $m+1$ vertices, a graph is built step by step by randomly selecting $m$ distinct parents for each new vertex, proportional to weights given by a linear function of the vertex degree. Besides extending the study of random MEC sizes beyond the Erd\H{o}s--R\'enyi setting, this allows us to investigate how the degree heterogeneity characteristic of preferential attachment affects identifiability from observational data. This is particularly relevant for applications in which the underlying causal network contains highly connected variables, a feature that is not captured by the comparatively homogeneous degree structure of Erd\H{o}s--R\'enyi graphs. 
Moreover, depending on the attachment parameters, we will see that the expected MEC size can remain bounded, grow logarithmically, or grow polynomially in the number of vertices.

Our analysis of the affine preferential attachment model combines combinatorial and probabilistic arguments. From a combinatorial point of view, using the characterization of MECs by Andersson, Madigan, and Perlman in~\cite{A.1997.EssGraph}, we prove that the MEC size is determined by the number of vertices in a particular subgraph of the skeleton that contains the initial $(m+1)$-clique and forms a $k$-tree with $k = m$. Here, the concept of \emph{$k$-trees}, first introduced in~\cite{BP.1969.ktree}, generalizes the notion of ordinary trees by starting with a $(k+1)$-clique, and recursively adding a new vertex together with edges connecting it to all vertices of an existing $k$-clique. Using this combinatorial input, we then change to a probabilistic perspective, and calculate first and second moments of the size of this subgraph, exploiting the recursive structure of the affine preferential attachment model. Here, a technical difficulty lies in the simultaneous choice of $m$ distinct edges, in contrast to sequential models which allow for a comparison to urn models.

\section{Model definition and main results}
\label{sec:mod_def}

In this section, we provide basic definitions on Markov equivalence classes (MECs), introduce the affine preferential attachment model, and present the main results.

For $n\in\N\coloneq\{1,2,\ldots\}$, define $[n]\coloneq\{1,\ldots,n\}$. Let $G\coloneq (V,E)$ be a directed acyclic graph (DAG) with labeled vertex set $V\coloneq[n]$ and directed edge set $E\subset V\times V$. We denote by $\cD_n$ the set of all labeled DAGs on $n$ vertices. As above, the skeleton of $G$ is the undirected graph obtained by replacing each directed edge by an undirected one, and a triple of distinct vertices $(a,b,c)\in V^3$ is called a $v$-structure if $(a,c),(b,c)\in E$, while $(a,b),(b,a)\notin E$. The figure below shows an example of a DAG, its skeleton, and its $v$-structures.

\begin{figure}[ht]
    \label{fig:DAG}
    \centering
    \begin{minipage}{0.32\textwidth}
        \centering
        \begin{tikzpicture}[>=stealth, thick, scale=1]
            \node (1) at (0,2) {$1$};
            \node (2) at (0,0) {$2$};
            \node (3) at (1,1) {$3$};
            \node (4) at (2,2) {$4$};
            \node (5) at (2,0) {$5$};

            \draw[->] (1) -- (3);
            \draw[->] (1) -- (4);
            \draw[->] (2) -- (3);
            \draw[->] (3) -- (4);
            \draw[->] (2) -- (5);
            \draw[->] (4) -- (5);
        \end{tikzpicture}

        \vspace{0.2cm}
        DAG $G$
    \end{minipage}
    \hfill
    \begin{minipage}{0.32\textwidth}
        \centering
        \begin{tikzpicture}[thick, scale=1]
            \node (1) at (0,2) {$1$};
            \node (2) at (0,0) {$2$};
            \node (3) at (1,1) {$3$};
            \node (4) at (2,2) {$4$};
            \node (5) at (2,0) {$5$};

            \draw[-] (1) -- (3);
            \draw[-] (1) -- (4);
            \draw[-] (2) -- (3);
            \draw[-] (3) -- (4);
            \draw[-] (2) -- (5);
            \draw[-] (4) -- (5);
        \end{tikzpicture}

        \vspace{0.2cm}
        Skeleton of $G$
    \end{minipage}
    \hfill
    \begin{minipage}{0.32\textwidth}
        \centering
        \begin{tikzpicture}[>=stealth, thick, scale=1]
            \node (1) at (0,2) {$1$};
            \node (2) at (0,0) {$2$};
            \node (3) at (1,1) {$3$};
            \node (4) at (2,2) {$4$};
            \node (5) at (2,0) {$5$};

            \draw[->, green] (1) -- (3);
            \draw[->, green] (2) -- (3);
            \draw[->, blue] (2) -- (5);
            \draw[->, blue] (4) -- (5);

            \draw[->] (1) -- (4);
            \draw[->] (3) -- (4);
        \end{tikzpicture}

        \vspace{0.2cm}
        $v$-structures in $G$
    \end{minipage}

    \caption{An example of a DAG $G\in\cD_5$, its skeleton, and its two $v$-structures, highlighted in blue and green. Note that $M(G)=1$ since the blue and green edges are fixed, reversing the edge $(1,4)$ would create a cycle $(1,3,4)$, and reversing the edge $(3,4)$ would create a $v$-structure $(2,4,3)$.}
\end{figure}
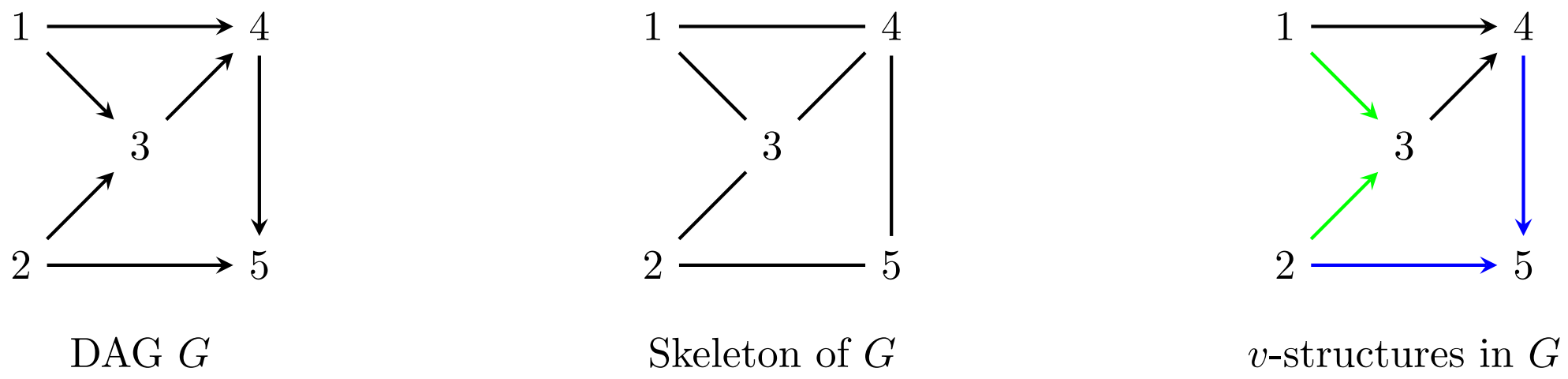

For a fixed DAG $G\in\cD_n$, we denote by $\cM(G)$ the set of all DAGs that have the same skeleton and the same $v$-structures as $G$. This set is the MEC of $G$ and we write $M(G)\coloneq\vert\cM(G)\vert$ for its size. For $v,w\in\N$, define $v\wedge w\coloneq\min\{v,w\}$ and $v\vee w\coloneq\max\{v,w\}$. We define the following class of recursive graphs, which contains the random graph models considered below.

\begin{definition}[Recursive $m$-DAG]
    Let $m\in\N$. We call a sequence $(D_n^{(m)})_{n\geq m+1}$ with $D_n^{(m)}\in\cD_n$ for all $n\geq m+1$ a \emph{recursive $m$-DAG} if it satisfies the following two properties.
    \begin{itemize}
        \item $D_{m+1}^{(m)}$ is a complete graph. For every pair of distinct vertices $v,w\in[m+1]$, the corresponding edge is directed from $v\wedge w$ to $v\vee w$.
        \item For each $i\geq m+1$, $D_{i+1}^{(m)}$ is obtained from $D_i^{(m)}$ by adding vertex $i+1$ together with $m$ directed edges $(j_1,i+1),\ldots,(j_m,i+1)$, where $j_1,\ldots,j_m$ are distinct vertices in $[i]$.
    \end{itemize}
\end{definition}

\begin{remark}
    \label{remark:MEC_1_DAG}
    The skeleton of a recursive $1$-DAG is a tree and the DAG contains no $v$-structures. Its MEC therefore consists precisely of the orientations obtained by choosing one vertex as the unique source and orienting all edges away from it. Hence, for every recursive $1$-DAG $D_n^{(1)}$,
    \begin{equation}
        M(D_n^{(1)})=n,
    \end{equation}
    a fact that we also recover as a special case of Proposition~\ref{prop:ktree}.\ensymboldremark
\end{remark}

By Remark~\ref{remark:MEC_1_DAG}, the MEC size of a recursive $1$-DAG does not depend on the attachment mechanism, so we assume $m\geq 2$ in the following. From the perspective of causal inference, the MEC size measures the ambiguity in recovering causal relationships from observational data.
Our goal is to study the size of MECs under a random graph model that captures structural features of real-world networks.  From the perspective of random graph theory, preferential attachment provides a natural model for networks with strongly heterogeneous degrees. In particular, linear preferential attachment produces power-law degree distributions~\cite{H.2024.RanGra2}, a characteristic feature of scale-free networks witnessed in many real-world phenomena. We consider in the following a more general mechanism, where recursive $m$-DAGs are generated by an affine preferential attachment rule. More precisely, for $m\geq 2$, let $a\in\R$ and $b\geq 0$ with $(a,b)\neq(0,0)$, and assume that $a/b>-m$ whenever $b>0$. We start from the monotonically labeled directed clique $A_{m+1}^{(m)}$ on $[m+1]$. For example, when $m=2$, this is the directed triangle with edges $1\to 2$, $1\to 3$ and $2\to 3$. Suppose that $A_i^{(m)}$ for some $i\geq m+1$ has already been constructed. For each $v\in[i]$, define its affine weight by
\begin{equation}
    w_v(i)\coloneq a+b\deg_i(v) , 
\end{equation}
where $\deg_i(v)$ denotes the total degree of $v$ in $A_i^{(m)}$. The new vertex $i+1$ chooses a random set $P_{i+1}$ of $m$ distinct vertices in $[i]$ according to
\begin{equation}
    \label{eq:intro_aff_weight}
    \prob\left(P_{i+1}=P\mid A_i^{(m)}\right) = \frac{\prod_{v\in P}w_v(i)} {\displaystyle\sum_{\substack{A\subseteq[i]\\ |A|=m}} \prod_{v\in A}w_v(i)},\quad P\subset[i],|P|=m
\end{equation}
and an edge directed towards $i+1$ is added from every vertex in $P_{i+1}$. This model contains both uniform attachment and linear preferential attachment as special cases. More precisely, if $b=0$, all vertices have the same weight and every $m$-subset of the existing vertices is chosen with the same probability, thus yielding a \emph{uniform recursive $m$-DAG}. If $b>0$, multiplying all weights by $1/b$ does not change the attachment probabilities. Hence, with
\begin{equation}
    \label{eq:def_delta}
    \delta\coloneq\frac{a}{b},
\end{equation}
the attachment weights are equivalently given by $\deg_i(v)+\delta$ with $i\geq m+1$, effectively reducing the model to the two parameters $m$ and $\delta$. In particular, $a=0$ gives linear preferential attachment with weights proportional to the vertex degrees.

Although the recursive construction allows for more general attachment rules, affine weights provide a natural and canonical choice. They encompass both uniform and linear preferential attachment and allow us to vary the degree distribution of the resulting graphs through the attachment parameters. This makes it possible to investigate how different degree structures influence the size of the MEC.

\subsection{Heuristics for the expected MEC size}

Before stating our main results, we first give a heuristic for how the attachment mechanism affects the expected MEC size. The argument predicts a phase transition depending on the parameters $m$ and $\delta$ as well as bounded, logarithmic and polynomial regimes that we establish in our main results.

For recursive $m$-DAGs, the MEC size is determined by the number of vertices in a particular subgraph containing the initial $(m+1)$-clique. More precisely, every new vertex whose parent set is contained in this initial clique contributes to the growth of this subgraph; see Proposition~\ref{prop:rec_dag_eg} for a precise result. Counting such vertices allows us to estimate the MEC size, since for uniform and preferential attachment the main contribution comes from new vertices attaching exclusively to the initial clique. For uniform attachment ($b=0$), the probability that vertex $i+1$ attaches to the initial clique is $(m+1)/\binom{i}{m} \sim (m+1)!{i^{-m}}$. Since we assume $m\geq2$, the expected number of such attachments remains bounded as $n\to\infty$. This is consistent with a bounded expected MEC size. On the other hand, for preferential attachment ($b>0$), to estimate the contribution of the initial clique, we consider the normalized attachment weights $\deg_i(v)+\delta$ for $i\geq m+1$. Since $A_i^{(m)}$ has $mi-m(m+1)/2$ edges, the total normalized weight is given by
\begin{equation}
    \sum_{v\in[i]}(\deg_i(v)+\delta)=(2m+\delta)i-m(m+1)\sim(2m+\delta)i,
\end{equation}
as $i\to\infty$. Following the continuous mean-field heuristic for affine preferential attachment, see e.g.~\cite[Chapter 8]{H.2016.RanGra1}, we approximate the evolution of the degree of a fixed vertex $v$ by
\begin{equation}
    \frac{d}{dt}(\deg_t(v)+\delta)\approx\frac{m}{2m+\delta}\frac{\deg_t(v)+\delta}{t}=\beta\frac{\deg_t(v)+\delta}{t},
\end{equation}
where $\beta\coloneq m/(2m+\delta)$. Since every vertex in the initial clique has degree $m$ at time $m+1$, this predicts
\begin{equation}
    \deg_t(v)+\delta\approx(m+\delta)\left(\frac{t}{m+1}\right)^\beta
\end{equation}
for each $v\in[m+1]$. In particular, the weights of the vertices in the initial clique are expected to grow like $t^\beta$. Consequently, the probability that a new vertex attaches exclusively to vertices in the initial clique is heuristically of order
\begin{equation}
    \prob\left(P_{t+1}\subseteq[m+1]\right)\approx\frac{t^{m\beta}}{t^m}=t^{-m(1-\beta)}.
\end{equation}
Here, the numerator reflects the weights of the $m$ selected vertices, while the denominator is expected to be of order $t^m$. Summing these probabilities suggests that the expected number of vertices attaching exclusively to the initial clique up to time $n$ is of order
\begin{equation}
    \sum_{t=m+1}^{n-1}t^{-m(1-\beta)}=
    \begin{cases}
        \cO(1), & m(1-\beta)>1,\\
        \Theta(\log n), & m(1-\beta)=1,\\
        \Theta(n^{1-m(1-\beta)}), & m(1-\beta)<1.
    \end{cases}
\end{equation}
Here, we use $O$ and $\Theta$ to describe how quantities grow as $n\to\infty$, i.e.~for nonnegative sequences $f(n)$ and $g(n)$, we write $f(n)=O(g(n))$ if $f(n)\leq Cg(n)$ for sufficiently large $n$ and a constant $C>0$ (that does not depend on $n$ but potentially on other parameters). Similarly, we write $f(n)=\Theta(g(n))$ if $cg(n)\leq f(n)\leq Cg(n)$ for sufficiently large $n$ and constants $0<c\leq C$. Related results have been established rigorously for a sequential preferential attachment model in which attachment targets are chosen sequentially and repetitions are allowed, see e.g.~\cite[Proposition~6.1]{S.2024.TopolPA}.

\subsection{Main results}
\label{sec:main_results}

By Remark~\ref{remark:MEC_1_DAG}, when $m=1$, the MEC size of the affine preferential attachment graph defined above is deterministically equal to the number of vertices. We therefore assume $m\geq 2$. The following theorem confirms the predicted growth rates and establishes a phase transition in the asymptotic order of the expected MEC size in this case.

\begin{theorem}\label{theo:exp_mec}
    Fix $m\geq 2$, $a\in\R$ and $b\geq 0$ such that $(a,b)\neq(0,0)$ and, if $b>0$, it holds that $a/b>-m$. Let $(A_n^{(m)})_{n\geq m+1}$ be the affine preferential attachment $m$-DAG defined above.
    \begin{enumerate}[label=(\alph*)]
        \item\label{theo:exp_mec_a} If $b=0$, we have as $n\to\infty,$
        \begin{equation}
            \E\left[M(A_n^{(m)})\right]=O(1).
        \end{equation}
        \item\label{theo:exp_mec_b} Suppose that $b>0$ and set
        \begin{equation}
            \label{eq:def_beta}
            \beta\coloneq \frac{m}{2m+\delta}, \quad \delta\coloneq \frac{a}{b}.
        \end{equation}
        Then, as $n\to\infty$,
        \begin{equation}
            \E\left[M(A_n^{(m)})\right] =
            \begin{cases}
                O(1), & m(1-\beta)>1,\\
                \Theta(\log n), & m(1-\beta)=1,\\
                \Theta\left(n^{1-m(1-\beta)}\right), & m(1-\beta)<1.
            \end{cases}
        \end{equation}
    \end{enumerate}
\end{theorem}
Theorem~\ref{theo:exp_mec} identifies precisely which affine preferential attachment parameter configurations produce bounded, logarithmic, and polynomial expected MEC sizes. For $b=0$, the expected MEC size stays bounded, while for $b>0$, in between the bounded and the polynomial regime, there is a phase transition with critical value
\begin{equation}
    \delta_0\coloneq -\frac{m(m-2)}{m-1}.
\end{equation}
Indeed, the condition $m(1-\beta)>1$ for the bounded regime is equivalent to $\delta>\delta_0$, at criticality the expected MEC size grows logarithmically, and for $-m<\delta<\delta_0$ it grows polynomially. What distinguishes affine preferential attachment from the previously studied models, in particular MECs for the Erd\H{o}s--R\'enyi DAG model from \cite{JES.2025.lbErdRen}, is the sharp transition in the expected MEC size depending on the attachment parameters with logarithmic growth at the threshold between the bounded and polynomial regimes. On the other hand, within the affine preferential attachment family, the bounded regime is the most favorable for causal inference based only on observational data, since the bounded MEC implies that the observational ambiguity does not increase with the size of the graph.

We next consider the fluctuations of the MEC size. For uniform attachment, i.e.~the case $b=0$, its upper tail decays exponentially, uniformly in $n$. For affine preferential attachment with $b>0$, its size is tight on the scale of its expectation and attains this scale with probability bounded away from zero.
\begin{theorem}\label{theo:fluc_mec}
    Fix $m\geq 2$, $a\in\R$ and $b\geq 0$ such that $(a,b)\neq(0,0)$ and, if $b>0$, it holds that $a/b>-m$. Let $(A_n^{(m)})_{n\geq m+1}$ be the affine preferential attachment $m$-DAG defined above.
    \begin{enumerate}[label=(\alph*)]
        \item\label{theo:fluc_mec_a} If $b=0$, then for every $\lambda>0$,
        \begin{equation}
        \label{eq:theo_expmom}
            \sup_{n\geq m+1}\E\left[\exp\left(\lambda M(A_n^{(m)})\right)\right]<\infty.
        \end{equation}
        In particular, for every $\lambda>0$ there exists a constant $C_\lambda<\infty$ such that, for every $x\geq 0$,
        \begin{equation}
        \label{eq:theo_exptail}
            \sup_{n\geq m+1}\prob\left(M(A_n^{(m)})\geq x\right)\leq C_\lambda e^{-\lambda x}.
        \end{equation}
        \item\label{theo:fluc_mec_b} Suppose that $b>0$. Then,
        \begin{equation}
            \sup_{n\geq m+1}\frac{\E\left[M(A_n^{(m)})^2\right]}{\E\left[M(A_n^{(m)})\right]^2}<\infty.
        \end{equation}
        In particular, there exists a constant $C<\infty$ such that, for every $x>0$,
        \begin{equation}
            \sup_{n\geq m+1}\prob\left(M(A_n^{(m)})\geq x\E\left[M(A_n^{(m)})\right]\right)\leq \frac{C}{x^2}.
        \end{equation}
        Moreover, for every $\theta\in(0,1)$ there exists a constant $c_\theta>0$ such that
        \begin{equation}
            \inf_{n\geq m+1}\prob\left(M(A_n^{(m)})\geq\theta\E\left[M(A_n^{(m)})\right]\right)\geq c_\theta.
        \end{equation}
    \end{enumerate}
\end{theorem}

The proofs of Theorems~\ref{theo:exp_mec} and~\ref{theo:fluc_mec} combine combinatorial and probabilistic arguments. We first derive an explicit formula for the MEC size of recursive $m$-DAGs using the characterization of MECs from~\cite{A.1997.EssGraph}. 
This characterization provides an algorithm for identifying the connected components formed by edges whose directions vary between elements of the MEC, called chain components, together with a way to recover the elements of the MEC from these components. 
We show that, for recursive $m$-DAGs, this algorithm reduces to a simple step-by-step scheme, with only one nontrivial chain component $\cC_n$ at step $n\geq m+1$, and a new vertex joins this component precisely when its parent set forms a clique within the component. 
Furthermore, we show by a combinatorial argument that the number of elements of the MEC for a recursive $m$-DAG of size $n\geq m+1$ depends only on the number of vertices $C_n$ in $\cC_n$. We then apply the resulting formula to the uniform attachment case $b=0$ and establish uniform bounds on all exponential moments of the MEC size, bounding the growth in $n$ of the exponential moments of $C_n$ by a simple recursion. This proves Theorems~\ref{theo:exp_mec}\ref{theo:exp_mec_a} and~\ref{theo:fluc_mec}\ref{theo:fluc_mec_a}. For the affine preferential attachment case $b>0$, we determine the asymptotic orders of the first and second moments of the MEC size, which suffices to prove Theorems~\ref{theo:exp_mec}\ref{theo:exp_mec_b} and~\ref{theo:fluc_mec}\ref{theo:fluc_mec_b}. To this end, we first derive a maximum degree estimate under the affine preferential attachment mechanism to control contributions from rare events. We then establish linear recursive bounds to derive the order of the expectation of the sum of weights of $m$-cliques in $\cC_n$ and an auxiliary quantity controlling its square, as $n\to\infty$. Here, we carefully estimate the increase from step $n$ to $n+1$ in the weights associated with existing cliques and clique pairs. This gives the leading contribution, while the contribution from newly created cliques is bounded separately. Together with the above formula relating $C_n$ to the MEC size, these bounds allow us to estimate the growth in $n$ of the first and second moments of the MEC size.

\subsection{Open problems}

Theorem~\ref{theo:fluc_mec}\ref{theo:fluc_mec_b} leaves open the question of whether stronger concentration estimates can be obtained for the MEC size in the preferential attachment regime $b>0$. While our second-moment estimates establish tightness on the scale of the expectation, they do not determine how strongly the MEC size fluctuates on this scale. Estimating higher moments could lead to sharper tail bounds and clarify to what extent the MEC size concentrates around its expectation.

A natural variant of our model is obtained by reversing the directions of the attachment edges, so that each newly added vertex points towards the $m$ older vertices to which it attaches. We have deliberately not pursued this variant here, since its MEC size appears likely to exhibit exponential growth, a behavior already observed in other random graph models. For many parameter choices in affine preferential attachment, the Benjamini--Schramm limit is known~\cite{BBCS.2014.BSlimitPAcond}. The limiting graph contains with positive probability a local configuration in which a vertex of degree one is adjacent to a vertex of degree two. In the reversed model, the edge joining such a pair can be reversed locally without restricting the corresponding choice for sufficiently separated copies of the same configuration. If one can show that a linear number of such configurations occur and control their dependence, this would suggest an exponential lower bound for the MEC size. More precisely, for a DAG with $n\in\N$ vertices, $N_n$ disjoint configurations of this type would yield at least $2^{N_n}$ distinct DAGs in the same MEC. Establishing the required number of configurations and dependence properties remains an interesting open problem.

Another natural direction is to consider superlinear preferential attachment. Instead of our affine weights, one may take
\begin{equation}
    w_v(i)\coloneq\deg_i(v)^\gamma, \quad \gamma>1,
\end{equation}
and otherwise use the same attachment mechanism. In the case $m=1$, superlinear preferential attachment exhibits a condensation phenomenon in which a single vertex attracts asymptotically almost all edges~\cite{SV.2019.SupLinPA}. The corresponding behavior for the model considered here with $m\geq 2$ distinct attachment vertices is less clear. One possible scenario is that $m$ vertices emerge as dominant attachment targets. Such a structure could lead to a MEC size of linear order rather than the logarithmic or polynomial regimes obtained above, but both the underlying graph structure and its consequences for the MEC size remain open.

\subsection{Organization of the paper}

The remainder of this paper is organized as follows. In Section~\ref{sec:comb_res}, we state and prove a combinatorial formula for the MEC size of a recursive $m$-DAG in terms of its chain components. Section~\ref{sec:exp_fluc_URD} contains the proofs of Theorems~\ref{theo:exp_mec}\ref{theo:exp_mec_a} and~\ref{theo:fluc_mec}\ref{theo:fluc_mec_a}. In Section~\ref{sec:prelim_PA}, we establish preliminary results for our affine preferential attachment model that are used in the subsequent analysis. Finally, Sections~\ref{sec:exp_PA} and~\ref{sec:fluc_PA} contain the proofs of Theorems~\ref{theo:exp_mec}\ref{theo:exp_mec_b} and~\ref{theo:fluc_mec}\ref{theo:fluc_mec_b}, respectively.

\section{Combinatorics on Markov equivalence class sizes of recursive graphs}
\label{sec:comb_res}

In this section, we prove that the size of the MEC of a recursive $m$-DAG can be reduced to the study of the size of a particular subgraph. In the construction of this subgraph, we determine at step $i$ if the newly added vertex $i$ in the creation of the recursive $m$-DAG (and $i$'s added edges) become part of this subgraph or stay in the complement forever. The reduction is based on an algorithm by Andersson, Madigan, and Perlman in~\cite{A.1997.EssGraph} for the calculation of the number of MEC elements for a given DAG. In several places in this section, we use definitions and notation from~\cite{A.1997.EssGraph}, which we now recall.

We begin with the notion of the essential graph, which provides a representation of an MEC by a single partially directed graph, i.e.~a graph containing both directed and undirected edges. It records precisely those edge orientations that are shared by all DAGs in the class.

\begin{definition}[Essential graph]
    Let $G$ be a DAG. The \emph{essential graph} $G^*$ has the same skeleton as $G$. An edge between two vertices $v$ and $w$ is directed as $v\to w$ in $G^*$ if $v\to w$ occurs in every $G'\in\cM(G)$, and in this case the edge is called \emph{essential}. Otherwise, the edge between $v$ and $w$ is undirected.
\end{definition}

Furthermore, we use the notion of strong protection from~\cite{A.1997.EssGraph}, which serves as a criterion for edges to preserve their direction in the construction of the essential graph.

\begin{definition}[Strong protection]
    \label{def:strongly-protected}
    A directed edge $a\to b$ in a partially directed graph is \emph{strongly protected} if at least one of the following configurations occurs as an induced subgraph.
    \begin{enumerate}[label=(\roman*)]
        \item \label{sp-antivstruc} There is a vertex $c$ such that \tikz[baseline=(a.base)]{
            \node (c) at (-0.8,0) {$c$};
            \node (a) at (0,0) {$a$};
            \node (b) at (0.8,0) {$b$};
            \draw[->] (c) -- (a);
            \draw[->] (a) -- (b);
        }, where $b$ and $c$ are not adjacent.
        \item \label{sp-vstructure} There is a vertex $c$ such that \tikz[baseline=(a.base)]{
            \node (a) at (0,0) {$a$};
            \node (b) at (0.8,0) {$b$};
            \node (c) at (1.6,0) {$c$};
            \draw[->] (a) -- (b);
            \draw[->] (c) -- (b);
        }, where $a$ and $c$ are not adjacent.
        \item \label{sp-circle} There is a vertex $c$ such that \tikz[baseline=(a.base)]{
            \node (a) at (0,0) {$a$};
            \node (b) at (1.4,0) {$b$};
            \node (c) at (0.7,0.6) {$c$};
            \draw[->] (a) -- (b);
            \draw[->] (a) -- (c);
            \draw[->] (c) -- (b);
        }.
        \item \label{sp-double} There are distinct vertices $c_1$ and $c_2$ such that 
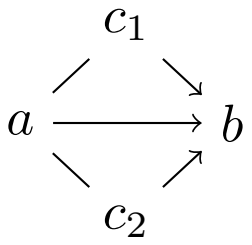
\tikz[baseline=(a.base)]{
            \node (a) at (0,0) {$a$};
            \node (b) at (1.4,0) {$b$};
            \node (c1) at (0.7,0.65) {$c_1$};
            \node (c2) at (0.7,-0.65) {$c_2$};
            \draw[->] (a) -- (b);
            \draw (a) -- (c1);
            \draw (a) -- (c2);
            \draw[->] (c1) -- (b);
            \draw[->] (c2) -- (b);
        }, where $c_1$ and $c_2$ are nonadjacent.
    \end{enumerate}
\end{definition}

The essential graph can now be obtained by the following construction algorithm of Andersson, Madigan, and Perlman~\cite{A.1997.EssGraph}.

\begin{algorithm}\label{alg:anders}
    Let $n\in\N$ and $G\in\cD_n$. Initialize $G_0\coloneq G$. For $j\geq 0$, construct $G_{j+1}$ from $G_j$ by simultaneously replacing every directed edge of $G_j$ that is not strongly protected in $G_j$ by an undirected edge. Continue until the procedure stabilizes. If $k$ is the smallest nonnegative integer such that $G_{k+1}=G_k$, then
    \begin{equation}
        G_k=G^*.
    \end{equation}
    In particular, the procedure terminates after at most $|E(G)|$ iterations.
\end{algorithm}

To describe the structure of $G^*$, we recall some graph-theoretic terminology. The \emph{chain components} of a partially directed graph are the connected components obtained by removing all directed edges, and we say that a chain component is \emph{nontrivial} if it contains at least two vertices. A partially directed graph is called a \emph{chain graph} if replacing each chain component by a single vertex while retaining all directed edges (and identifying duplicated edges) produces a DAG. For example, the graph 
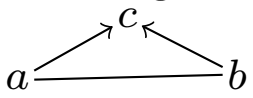
\tikz[baseline=0pt, x=2ex, y=2ex, every node/.style={anchor=base, font=\footnotesize, inner sep=0.7pt}]{
    \node (a) at (-2.4,-0.45) {$a$};
    \node (b) at ( 2.4,-0.45) {$b$};
    \node (c) at (0,0.9) {$c$};
    \draw (a) -- (b);
    \draw[->] (a) -- (c);
    \draw[->] (b) -- (c);
} has chain components $\{a,b\}$ and $\{c\}$, of which only $\{a,b\}$ is nontrivial. After contraction, the two arrows into $c$ become a single arrow $\{a,b\}\to\{c\}$, so the original graph is a chain graph. Andersson, Madigan, and Perlman show in Proposition~4.1 of~\cite{A.1997.EssGraph} that the essential graph $G^*$ is a chain graph. Proposition~\ref{prop:rec_dag_eg} below shows that, for recursive $m$-DAGs, Algorithm~\ref{alg:anders} takes a particularly simple form. This allows us to track the growth of the chain component containing the initial $(m+1)$-clique under any attachment mechanism (in particular affine preferential attachment) and thereby analyze the MEC size. For convenience, we call a clique consisting entirely of undirected edges an \emph{undirected clique}.

\begin{proposition}
    \label{prop:rec_dag_eg}
    Let $m\in\N$ and let $(D_n^{(m)})_{n\geq m+1}$ be a recursive $m$-DAG. Then, the corresponding sequence of essential graphs $((D_n^{(m)})^*)_{n\geq m+1}$ is constructed in the following way: $(D_{m+1}^{(m)})^*$ is the complete undirected graph on the vertex set $[m+1]$. For $i\geq m+1$, we construct $(D_{i+1}^{(m)})^*$ from $(D_i^{(m)})^*$ by adding vertex $i+1$ and the $m$ inbound edges of $i+1$ in $D_{i+1}^{(m)}$. If the parent set of $i+1$ in $D_{i+1}^{(m)}$ forms an undirected clique in $(D_i^{(m)})^*$, then we remove the edge directions of the $m$ edges of $i+1$ in $(D_{i+1}^{(m)})^*$. Otherwise, we keep the directions of these edges in $(D_{i+1}^{(m)})^*$.
\end{proposition}
\begin{proof}
    For $m=1$, every parent set is an undirected clique, and the claim follows immediately. We therefore assume $m\geq2$ in the following.

    We proceed by induction on $i$. For $i=m+1$, the graph $D_{i}^{(m)}$ has the complete graph as its skeleton, and contains no $v$-structures. Hence, all acyclic orientations of its skeleton are Markov equivalent and $(D_{i}^{(m)})^*$ is the complete undirected graph on $[m+1]$. Now suppose that the statement holds for some $i\geq m+1$. Let $\cC_i$ denote the chain component of $(D_i^{(m)})^*$ containing $[m+1]$. We additionally use the induction hypothesis that $\cC_i$ is the only nontrivial chain component, which is true for $i=m+1$. 
    In particular, no directed edge points into $\cC_i$. Indeed, the initial clique is undirected, and every vertex that subsequently joins $\cC_i$ has all its incoming edges made undirected when it is added. 
    Any edges introduced at later steps are initially directed away from that vertex and can only subsequently become undirected. Let $P\subseteq[i]$ be the set of the $m$ parents of $i+1$ in $D_{i+1}^{(m)}$. Since the vertex $i+1$ is a sink in $D_{i+1}^{(m)}$, its addition cannot create a new strongly protecting configuration for a directed edge whose two endpoints lie in $[i]$. 
    We may therefore first apply Algorithm~\ref{alg:anders} to the subgraph induced by $[i]$, which by the induction hypothesis yields $(D_i^{(m)})^*$, and afterwards to the newly created edges from $P$ to $i+1$. 
    Thus, it remains to determine the directions of the edges between $P$ and $i+1$.

    Suppose first that $P$ forms an undirected clique in $(D_i^{(m)})^*$. Then we must have $P\subseteq\cC_i$. Consider some $v\in P$. We show now that $v\to i+1$ is not strongly protected. Indeed, configuration~\ref{sp-antivstruc} cannot occur since it would require a directed edge pointing into $v\in\cC_i$. Configuration~\ref{sp-vstructure} cannot occur since all vertices in $P$ are adjacent. Configuration~\ref{sp-circle} cannot occur since every edge between two vertices of $P$ is undirected. Finally, Configuration~\ref{sp-double} cannot occur since it requires two nonadjacent vertices in $P$. Thus none of the edges directed toward $i+1$ is strongly protected and Algorithm~\ref{alg:anders} removes all of their directions. Consequently, $i+1$ joins $\cC_i$ by $m$ undirected edges. The enlarged component is again the only chain component containing undirected edges.

    Suppose now that $P$ does not form an undirected clique in $(D_i^{(m)})^*$. We distinguish two cases.

    \textbf{Case $P\subseteq\cC_i$.} Since all edges within $\cC_i$ are undirected, there exist distinct vertices $v,w\in P$ that are not adjacent. Hence
    \begin{equation}
        v\longrightarrow i+1\longleftarrow w
    \end{equation}
    is a $v$-structure, and the edges $v\to i+1$ and $w\to i+1$ are strongly protected by Configuration~\ref{sp-vstructure}. Consider any $u\in P\setminus\{v,w\}$. If $u$ is not adjacent to at least one of $v$ and $w$, then $u\to i+1$ is strongly protected by Configuration~\ref{sp-vstructure}. Otherwise, $u$ is adjacent to both $v$ and $w$. Since $u,v,w\in\cC_i$, the edges between $u$ and $v$ and between $u$ and $w$ are undirected. Together with the nonadjacency of $v$ and $w$, this gives Configuration~\ref{sp-double} for $u\to i+1$. Thus every edge directed toward $i+1$ is strongly protected.

    \textbf{Case $P\not\subseteq\cC_i$.} We first show that $v\to i+1$ is strongly protected for every $v\in P\setminus\cC_i$. Note that the vertex $v$ was added after the initial graph, i.e., it has a label of at least $m+2$, and did not join the chain component when it was added. By the induction hypothesis, its $m$ inbound edges are therefore all directed in $(D_i^{(m)})^*$. Let $Q_v$ be the set of these $m$ vertices. Since $v\in P$ and $|P|=m$, the set $P\setminus\{v\}$ contains only $m-1$ vertices. We can therefore choose some $c\in Q_v\setminus P$. Then $c\to v$ is directed in $(D_i^{(m)})^*$, while $c$ and $i+1$ are not adjacent since $c\notin P$. Hence
    \begin{equation}
        c\longrightarrow v\longrightarrow i+1
    \end{equation}
    strongly protects $v\to i+1$ by Configuration~\ref{sp-antivstruc}. Finally, consider $u\in P\cap\cC_i$ and fix some $v\in P\setminus\cC_i$. If $u$ and $v$ are not adjacent, then
    \begin{equation}
        u\longrightarrow i+1\longleftarrow v
    \end{equation}
    strongly protects $u\to i+1$ by Configuration~\ref{sp-vstructure}. If $u$ and $v$ are adjacent, then the edge between them cannot be undirected, since every undirected edge belongs to $\cC_i$ and $v\notin\cC_i$. Hence the edge is directed, and since no directed edge points into $\cC_i$, by the induction hypothesis, its direction must be $u\to v$. Thus
    \begin{equation}
        u\longrightarrow v\longrightarrow i+1,
    \end{equation}
    and together with $u\to i+1$ this strongly protects $u\to i+1$ by Configuration~\ref{sp-circle}.

    We have therefore shown that whenever $P$ is not an undirected clique in $(D_i^{(m)})^*$, all $m$ edges directed toward $i+1$ are strongly protected and retain their directions under Algorithm~\ref{alg:anders}. In this case $\cC_i$ remains unchanged. This preserves the induction hypothesis and completes the proof.
\end{proof}

In particular, Proposition~\ref{prop:rec_dag_eg} implies that there is exactly one nontrivial chain component $\cC_i$ in the essential graph of a recursive $m$-DAG at step $i\geq m+1$, and at each subsequent step, this component either grows by one vertex with $m$ edges or stays the same. More precisely, Proposition~\ref{prop:rec_dag_eg} implies that the unique nontrivial chain component of the sequence $((D_n^{(m)})^*)_{n\geq m+1}$ is a so-called $k$-tree with $k= m$. A $k$-tree is a generalization of a tree, first introduced in~\cite{BP.1969.ktree}.
\begin{definition}[$k$-tree]
    \label{def:ktree}
    Let $k\in\N$. A \emph{$k$-tree} is an undirected graph constructed recursively by starting with the complete graph on $k+1$ vertices and repeatedly adding a new vertex whose neighbors form a $k$-clique in the graph constructed so far.
\end{definition}
Indeed, the unique nontrivial chain component of the sequence $((D_n^{(m)})^*)_{n\geq m+1}$ initially consists of the complete graph on $[m+1]$, and whenever the chain component grows, the newly added vertex is connected by undirected edges to all vertices of an existing $m$-clique.

We again need some graph-theoretic facts and definitions. An undirected graph is called \emph{chordal} if every cycle of length at least four contains an edge connecting two nonconsecutive vertices of the cycle. A \emph{perfect ordering} of an undirected graph with $r\in\N$ vertices is a vertex ordering $(v_1,\ldots,v_r)$ such that, for every $i\in[r]$, the neighbors of $v_i$ among $v_1,\ldots,v_{i-1}$ form a clique. An undirected graph admits a perfect ordering if and only if it is chordal.

\begin{figure}[htbp]
    \centering
    \begin{tikzpicture}[vertex/.style={circle,draw,minimum size=5.5mm,inner sep=1pt}]
        \foreach \shift/\edgestyle in {0/-,4.8/->} {
            \begin{scope}[xshift=\shift cm]
                \node[vertex] (a) at (0,0) {$a$};
                \node[vertex] (b) at (1.2,0) {$b$};
                \node[vertex] (c) at (2.4,0.8) {$c$};
                \node[vertex] (d) at (2.4,-0.8) {$d$};
                \foreach \u/\v in {a/b,a/c,b/c,a/d,b/d} {
                    \draw[\edgestyle] (\u) -- (\v);
                }
            \end{scope}
        }
        \node at (3.6,0) {$\longrightarrow$};
    \end{tikzpicture}
    \caption{A chordal graph (left) and the perfect orientation induced by the perfect ordering $(a,b,c,d)$ (right). The earlier neighbors of both $c$ and $d$ are $a$ and $b$, which form a clique. Since $c$ and $d$ are not adjacent, $(a,b,d,c)$ is also a perfect ordering and induces the same orientation.}
    \label{fig:perfect_orientation}
\end{figure}
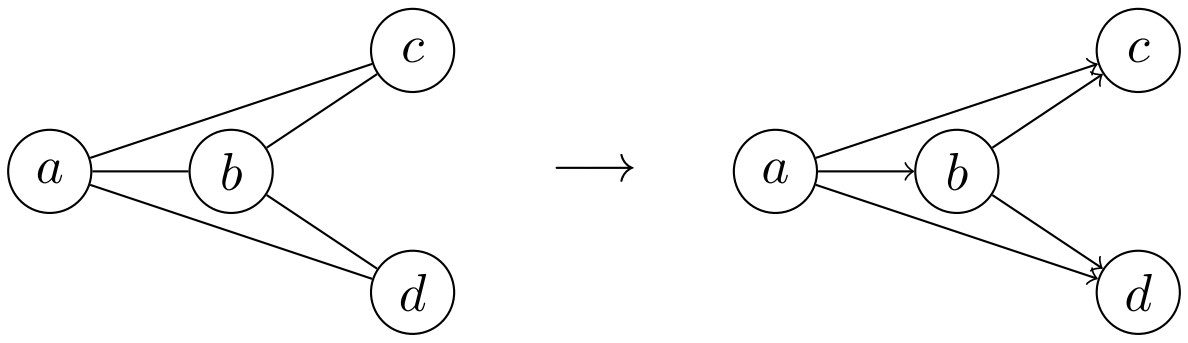

Andersson, Madigan, and Perlman show in Proposition~4.1 and Proposition~4.2 of~\cite{A.1997.EssGraph} that each chain component of an essential graph is chordal, and they characterize the DAGs in the corresponding MEC in terms of perfect orientations. A \emph{perfect orientation} of a chain component with $r\in\N$ vertices is obtained from a perfect ordering $(v_1,\ldots,v_r)$ by orienting every edge $\{v_i,v_j\}$ with $1\leq i<j\leq r$ as $v_i\to v_j$. Andersson et al.\ show that every DAG in $\cM(G)$ can be recovered from $G^*$ by retaining its directed edges and choosing independently for each chain component one of its perfect orientations. However, the correspondence between perfect orderings and perfect orientations is not one-to-one in general, since distinct perfect orderings of a chain component may induce the same perfect orientation, as illustrated in Figure~\ref{fig:perfect_orientation}. Consequently, when determining the size of an MEC, one must count the distinct perfect orientations rather than the perfect orderings themselves.

Counting the distinct perfect orientations of a chordal graph is a nontrivial problem in general (see e.g.~\cite{HJY.2015.RootedCC}). However, for $k$-trees, the following proposition gives an explicit formula depending only on $k$ and the number of vertices of the $k$-tree. The $k$-trees arising as the unique nontrivial chain components in Proposition~\ref{prop:rec_dag_eg} form a particular subclass of chordal graphs. As we prove in the following proposition, their distinct perfect orientations can be parametrized by ordered $k$-cliques, which leads to an explicit formula for the size of the corresponding MEC. In particular, this formula depends only on the number of vertices of the $k$-tree and not on its internal structure.

\begin{proposition}
    \label{prop:ktree}
    Let $k,r\in\N$ with $r\geq k+1$, and let $T$ be a $k$-tree on $r$ vertices. The number of distinct perfect orientations of $T$ is exactly
    \begin{equation}
        \label{eq:prop_size_ktree}
        k!\bigl(k(r-k)+1\bigr).
    \end{equation}
    In particular, if $G$ is a DAG with skeleton $T$ and no $v$-structures, then $M(G)=k!\bigl(k(r-k)+1\bigr)$.
\end{proposition}
\begin{proof}
    Let $\mathcal{D}_{\mathrm{perf}}(T)$ denote the set of perfect orientations of $T$ and let $\mathcal{K}_k^{\mathrm{ord}}(T)$ denote the set of its ordered $k$-cliques. To prove the first claim, we show that the map
    \begin{equation}
        \Phi\colon\mathcal{D}_{\mathrm{perf}}(T)\longrightarrow\mathcal{K}_k^{\mathrm{ord}}(T),\quad D\longmapsto(v_1,\ldots,v_k),
    \end{equation}
    where $(v_1,\ldots,v_r)$ is any perfect ordering inducing $D$, is well-defined and bijective. Once this is established, the first claim follows from $|\mathcal{D}_{\mathrm{perf}}(T)|=|\mathcal{K}_k^{\mathrm{ord}}(T)|=k!\bigl(k(r-k)+1\bigr)$. For the second equality, note that $T$ has $(k+1)+k(r-(k+1))=k(r-k)+1$ distinct $k$-cliques as adding a new vertex $i>k+1$ gives exactly $k$ additional $k$-cliques, and each of these admits $k!$ orderings.

    We first prove that $\Phi$ is well-defined. Let $D\in\mathcal{D}_{\mathrm{perf}}(T)$ and let $(v_1,\ldots,v_r)$ be a perfect ordering inducing $D$. For every $i\in[r]$, the parents of $v_i$ must belong to $\{v_1,\ldots,v_{i-1}\}$, and therefore $v_i$ has at most $i-1$ parents. Since the parents together with $v_i$ form a clique in the skeleton of $D$ and the largest clique in a $k$-tree has size $k+1$, the indegree of $v_i$ is also at most $k$. Consequently,
    \begin{equation}
        d^-(v_i)\leq\min\{k,i-1\}.
    \end{equation}
    Since a $k$-tree on $r$ vertices has exactly $kr-\frac{(k+1)k}{2}$ edges (see e.g.~\cite{BP.1969.ktree}), it follows that
    \begin{equation}
        \sum_{i=1}^r d^-(v_i)=kr-\frac{(k+1)k}{2}=\sum_{i=1}^r\min\{k,i-1\}.
    \end{equation}
    Consequently, equality must hold in the above bound for every $i$, i.e.,
    \begin{equation}
        d^-(v_i)=\min\{k,i-1\}.
    \end{equation}
    In particular, for every $j\in[k]$, the vertex $v_j$ is the unique vertex of indegree $j-1$, since all remaining vertices have indegree $k$. Hence the ordered tuple $(v_1,\ldots,v_k)$ is uniquely determined by $D$ and does not depend on the choice of perfect ordering. Moreover, $v_k$ has exactly $k-1$ parents, which must be $v_1,\ldots,v_{k-1}$. Since these parents form a clique, the vertices $v_1,\ldots,v_k$ form a $k$-clique. Therefore, $\Phi$ is well-defined.

    We prove that $\Phi$ is bijective by showing, via induction on $r$, that every ordered $k$-clique $C=(u_1,\ldots,u_k)$ has exactly one preimage under $\Phi$.

    First, let $r=k+1$. Then $T$ is the complete graph on $k+1$ vertices. Let $v$ denote the remaining vertex outside of $C$. The ordering $(u_1,\ldots,u_k,v)$ is perfect and induces an orientation $D$ with $\Phi(D)=C$. Moreover, this orientation is unique, since every perfect ordering inducing an orientation with image $C$ must begin with $(u_1,\ldots,u_k)$ and end with $v$.

    Now suppose that $r>k+1$ and that the claim holds for all $k$-trees with fewer than $r$ vertices. By~\cite[Remark~1]{CFP.2010.ktree}, the $k$-tree $T$ contains a simplicial vertex $v$ of degree $k$ outside $C$, and $T\setminus\{v\}$ is again a $k$-tree containing $C$. By the induction hypothesis, there is a unique perfect orientation $D'$ of $T\setminus\{v\}$ with $\Phi(D')=C$. Let $(w_1,\ldots,w_{r-1})$ be a perfect ordering inducing $D'$. Since $v$ is simplicial, $(w_1,\ldots,w_{r-1},v)$ is a perfect ordering of $T$. The corresponding perfect orientation $D$ agrees with $D'$ on $T\setminus\{v\}$ and directs every edge incident to $v$ toward $v$. Since appending $v$ does not change the first $k$ vertices of the perfect ordering, we obtain $\Phi(D)=\Phi(D')=C$. Thus $C$ has at least one preimage. To show uniqueness, consider any perfect orientation $\widetilde{D}$ with $\Phi(\widetilde{D})=C$. By the above proof of well-definedness, every vertex outside $C$ has indegree $k$. Since $v$ has degree $k$, every edge incident to $v$ must be directed toward $v$. Deleting $v$ from a perfect ordering inducing $\widetilde{D}$ yields a perfect ordering of $T\setminus\{v\}$. Since $v\notin C$, the first $k$ vertices of this ordering remain unchanged, so the restriction of $\widetilde{D}$ to $T\setminus\{v\}$ is a perfect orientation whose image under $\Phi$ is again $C$. By the induction hypothesis, this restriction must coincide with $D'$. Hence $\widetilde{D}=D$, which shows that $\Phi$ is bijective, and thus proves the first claim.

    We now prove the second claim. Since $G$ contains no $v$-structures,~\cite[Corollary~4.3]{A.1997.EssGraph} establishes that its essential graph $G^*$ is completely undirected and therefore coincides with $T$. Since $T$ is connected, $G^*=T$ consists of a single chain component. Hence the MEC of $G$ consists precisely of the perfect orientations of $T$, and the second claim follows from~\eqref{eq:prop_size_ktree}.
\end{proof}

\begin{remark}
    Since a $1$-tree is simply a tree, we recover in Proposition~\ref{prop:ktree} the fact that for a DAG on $r$ vertices without $v$-structures, whose skeleton is a tree, the size of its MEC is exactly $r$. Thus the structural similarity of $k$-trees to trees translates to their MEC sizes having the same order. \ensymboldremark
\end{remark}

Combining Propositions~\ref{prop:rec_dag_eg} and~\ref{prop:ktree}, we see that the size of the MEC of a recursive $m$-DAG depends only on the number of vertices in the unique nontrivial chain component of its essential graph.

\begin{corollary}
    \label{cor:size_cc}
    Let $m\in\N$ and let $(D_n^{(m)})_{n\geq m+1}$ be a recursive $m$-DAG. For each $n\geq m+1$, let $C_n\coloneq|\cC_n|$ denote the number of vertices in the unique nontrivial chain component of $(D_n^{(m)})^*$. Then,
    \begin{equation}
        M(D_n^{(m)})=m!\bigl(m(C_n-m)+1\bigr).
    \end{equation}
\end{corollary}

To investigate the MEC sizes of the families of graphs that we consider in this paper, it is therefore sufficient to study the behavior of the quantity $C_n$.

\section{Expectation and fluctuations of Markov equivalence class sizes for uniform attachment}
\label{sec:exp_fluc_URD}

In this section, we prove Theorems~\ref{theo:exp_mec}\ref{theo:exp_mec_a} and~\ref{theo:fluc_mec}\ref{theo:fluc_mec_a} using Proposition~\ref{prop:rec_dag_eg} and Corollary~\ref{cor:size_cc}. These results allow us to study the MEC size through the number of vertices in the unique nontrivial chain component of the essential graph. As explained in Section~\ref{sec:mod_def}, we assume that $m\geq 2$, and note that the affine preferential attachment $m$-DAG with $b=0$ corresponds to a uniform recursive $m$-DAG. We first establish Theorem~\ref{theo:exp_mec}\ref{theo:exp_mec_a} by showing that, for a uniform recursive $m$-DAG, the expected one-step growth of the underlying $m$-tree component depends linearly on its current size, allowing us to derive by recursion a closed formula for its expectation.

\begin{proof}[Proof of Theorem~\ref{theo:exp_mec}\ref{theo:exp_mec_a}]
    For $n\geq m+1$, let $C_n\coloneq|\cC_n|$ denote the number of vertices in the unique nontrivial chain component of $(A_n^{(m)})^*$. By Proposition~\ref{prop:rec_dag_eg}, the graph induced by this chain component is an $m$-tree (see Definition~\ref{def:ktree}). Since an $m$-tree on $c$ vertices contains exactly $m(c-m)+1$ cliques of size $m$, there are precisely
    \begin{equation}
        \label{eq:Kn}
        K_n\coloneq m(C_n-m)+1
    \end{equation}
    possible parent sets for which, when selected, vertex $n+1$ joins the chain component. Since $b=0$, the parent set of vertex $n+1$ is uniformly distributed over the $\binom{n}{m}$ subsets of $[n]$ of size $m$, and therefore
    \begin{equation}
        \label{eq:trans_pr_Cn_unif}
        \prob\left(C_{n+1}=C_n+1 \mid C_n\right) = \frac{K_n}{\binom{n}{m}}.
    \end{equation}
    Note that $K_{n+1}=K_n+m$ if the chain component grows, and $K_{n+1}=K_n$ otherwise. Hence, we obtain
    \begin{equation}
        \E\left[K_{n+1}\mid C_n\right] = K_n\left(1+\frac{m}{\binom{n}{m}}\right).
    \end{equation}
    Taking expectations and iterating, using $C_{m+1}=m+1$ and hence $K_{m+1}=m+1$, yields
    \begin{equation}
        \E[K_n] = (m+1)\prod_{i=m+1}^{n-1} \left(1+\frac{m}{\binom{i}{m}}\right).
    \end{equation}
    Since $m\geq2$, we have $\sum_{i=m+1}^{\infty}\binom{i}{m}^{-1}<\infty$, and therefore the product on the right-hand side is bounded uniformly in $n$. Finally, Corollary~\ref{cor:size_cc} gives
    \begin{equation}
        M(A_n^{(m)})=m!K_n,
    \end{equation}
    and consequently
    \[
        \E\left[M(A_n^{(m)})\right] = m!(m+1)\prod_{i=m+1}^{n-1} \left(1+\frac{m}{\binom{i}{m}}\right) = O(1). \qedhere
    \]
\end{proof}

We now have all tools in order to prove Theorem~\ref{theo:fluc_mec}\ref{theo:fluc_mec_a} by showing recursively that all exponential moments of the size of the nontrivial chain component of the essential graph are uniformly bounded in $n$. Then, by Corollary~\ref{cor:size_cc}, these bounds transfer directly to the MEC size, while the tail estimates follow from an application of Markov's inequality.

\begin{proof}[Proof of Theorem~\ref{theo:fluc_mec}\ref{theo:fluc_mec_a}]
    For $n\geq m+1$, recall the quantity $K_n$ from~\eqref{eq:Kn} in the preceding proof. Since $M(A_n^{(m)})=m!K_n$ by Corollary~\ref{cor:size_cc}, it suffices for~\eqref{eq:theo_expmom} to show that, for every $t>0$,
    \begin{equation}
        \sup_{n\geq m+1}\E\left[e^{tK_n}\right]<\infty.
    \end{equation}
    By \eqref{eq:trans_pr_Cn_unif}, $K_n$ increases by $m$ with probability $K_n/\binom{n}{m}$, and otherwise it remains unchanged. Thus, setting $\alpha_n\coloneq\binom{n}{m}^{-1}$, we obtain for every $s>0$
    \begin{equation}
        \label{eq:uniform_exp_rec}
        \E\left[e^{sK_{n+1}}\mid K_n\right] = e^{sK_n}\left(1+(e^{ms}-1)\alpha_nK_n\right)\leq \exp\left(\bigl(s+\alpha_n(e^{ms}-1)\bigr)K_n\right),
    \end{equation}
    where we used, for $x\in\R$, the basic inequality $1+x\leq e^x$. Fix $t>0$. Since we have $\sum_{i=m+1}^{\infty}\alpha_i<\infty$, one may choose $N\geq m+1$ sufficiently large such that
    \begin{equation}
        (e^{m(t+1)}-1)\sum_{i=N}^{\infty}\alpha_i\leq1.
    \end{equation}
    In the case $n>N$, we iterate \eqref{eq:uniform_exp_rec} backwards from $n$ to $N$, and take expectations in each step. Whenever the parameter $s$ is at most $t+1$, its increase at step $i$ is bounded from above by $\alpha_i(e^{m(t+1)}-1)$. Starting from $t$, this implies inductively that the parameter before step $i=n,\ldots,N$ is at most
    \begin{equation}
        t+(e^{m(t+1)}-1)\sum_{j=i+1}^{n-1}\alpha_j\leq t+1.
    \end{equation}
    Indeed, the bound is preserved at each step since $(e^{m(t+1)}-1)\sum_{j=N}^{\infty}\alpha_j\leq1$. Hence, it follows that
    \begin{equation}
        \E\left[e^{tK_n}\right] \leq \E\left[e^{(t+\alpha_{n-1}(e^{m(t+1)}-1))K_{n-1}}\right]\leq \cdots\leq \E\left[e^{\left(t+(e^{m(t+1)}-1)\sum_{i=N}^{n-1}\alpha_i\right)K_N}\right]\leq \E\left[e^{(t+1)K_N}\right].
    \end{equation}
    Using $K_N=m(C_N-m)+1\leq m(N-m)+1$, we further obtain
    \begin{equation}
        \E\left[e^{tK_n}\right]\leq \exp\left((t+1)(m(N-m)+1)\right).
    \end{equation}
    The same bound holds for $n\leq N$ since $K_n\leq m(n-m)+1$. Consequently, for every $t>0$,
    \begin{equation}
        \sup_{n\geq m+1}\E\left[e^{tK_n}\right]<\infty.
    \end{equation}
    Recalling that $M(A_n^{(m)})=m!K_n$, we conclude that, for every $\lambda>0$,
    \begin{equation}
        \sup_{n\geq m+1}\E\left[e^{\lambda M(A_n^{(m)})}\right]<\infty.
    \end{equation}
    In particular, setting $C_\lambda\coloneq\sup_{n\geq m+1}\E\left[e^{\lambda M(A_n^{(m)})}\right]$, the exponential Markov inequality gives for every $x\geq0$,
    \begin{equation}
        \sup_{n\geq m+1}\prob\left(M(A_n^{(m)})\geq x\right)\leq C_\lambda e^{-\lambda x}.
    \end{equation}
    This coincides with~\eqref{eq:theo_exptail}, completing the proof.
\end{proof}

\section{Preliminaries on preferential attachment}
\label{sec:prelim_PA}

The goal of this section is to derive auxiliary estimates for the first- and second-moment calculation of the MEC size of the affine preferential attachment graph with $b>0$ and $m\geq 2$, introduced in Section~\ref{sec:mod_def}. These estimates will be used in Sections~\ref{sec:exp_PA} and~\ref{sec:fluc_PA} for the proofs of Theorems~\ref{theo:exp_mec}\ref{theo:exp_mec_b} and~\ref{theo:fluc_mec}\ref{theo:fluc_mec_b}. Having completed the analysis of the case $b=0$, we now use the single affine parameter $\delta>-m$, defined in~\eqref{eq:def_delta}, instead of the two parameters $a$ and $b$.

We first establish a stretched exponential tail bound for the maximum total degree in the affine preferential attachment model. This bound will allow us to control bad event contribution when analyzing the size of the unique nontrivial chain component in the corresponding essential graph. Although sharper maximum-degree estimates are available for other preferential attachment models (see e.g.~\cite[Theorem 8.14]{H.2016.RanGra1}), the bound below suffices for our purposes. Following the strategy of~\cite{ABS.2023.expanderPAcond}, we construct a supermartingale from the sum of squared attachment weights and apply the Azuma-Hoeffding inequality. The argument uses the following elementary inequality from~\cite[Lemma D.1]{ABS.2023.expanderPAcond}.

\begin{lemma}\label{lem:weighted_rearrangement}
    Let $0<a_1\leq a_2\leq\cdots\leq a_n$ and $b_1\geq b_2\geq\cdots\geq b_n>0$. Then
    \begin{equation}
        \frac{\sum_{i=1}^n b_i a_i^2}{\sum_{i=1}^n b_i a_i}\leq\frac{\sum_{i=1}^n a_i^2}{\sum_{i=1}^n a_i}.
    \end{equation}
\end{lemma}

 Recall $\beta \in (0,1)$ from~\eqref{eq:def_beta}. Proposition~\ref{prop:max_degree_affine} adapts~\cite[Proposition D.2]{ABS.2023.expanderPAcond} on the tails of the maximal degree to the affine preferential attachment model considered here. It also allows any degree threshold $n^\alpha$ with $\alpha>\max\{3/4,\beta\}$, in place of the threshold $n^{7/8}$ used in \cite{ABS.2023.expanderPAcond}.

\begin{proposition}\label{prop:max_degree_affine}
    Let $m\geq 2$ and $\delta>-m$. Consider the affine preferential attachment model starting from the monotonically labeled directed clique $A_{m+1}^{(m)}$ on $[m+1]$, where $A_{i+1}^{(m)}$ is created from $A_i^{(m)}$ for $i\geq m+1$ by adding the new vertex $i+1$ connecting to $m$ distinct vertices according to the attachment law in~\eqref{eq:intro_aff_weight} with edges directed towards $i+1$. Let $M_n\coloneq \max_{v\in[n]}\deg_n(v)$ denote the maximum total degree in $A_n^{(m)}$. Then, for every $\alpha\in(\max\{3/4,\beta\},1)$, there exist constants $c,\eta>0$, depending only on $m$, $\delta$, and $\alpha$, such that, for all sufficiently large $n\in\N$,
    \begin{equation}
        \prob(M_n>n^\alpha)\leq\exp(-cn^\eta).
    \end{equation}
\end{proposition}
\begin{proof}
    Fix $\alpha\in(\max\{3/4,\beta\},1)$. For $i\geq m+1$, set $w_v(i)\coloneq\deg_i(v)+\delta$ and $R_i\coloneq\sum_{v=1}^i w_v(i)^2$. Since every vertex has degree at least $m$ and $\delta>-m$, all weights $w_v(i)$ are positive. Starting from the complete graph on $[m+1]$, the graph at time $i$ has precisely $(m(m+1))/2+m(i-m-1)$ edges. Hence the total weight is given by
    \begin{equation}
        \label{eq:total_affine_weight}
        W_i\coloneq\sum_{v=1}^i w_v(i)=(2m+\delta)i-m(m+1).
    \end{equation}
    For $v\in[i]$, let $q_v(i)$ be the sum of $\prod_{r=2}^m w_{k_r}(i)$ over all ordered pairwise distinct $(m-1)$-tuples $(k_2,\ldots,k_m)$ not containing $v$. This allows us to express the marginal probability that, in step $i+1$, a specified new edge attaches to $v$ as
    \begin{equation}
        \label{eq:marg_prop_attach_affPA}
        \frac{w_v(i)q_v(i)}{\sum_{u=1}^i w_u(i)q_u(i)}.
    \end{equation}
    For vertices $u,v$, if $w_v(i)\geq w_u(i)$, then $q_v(i)\leq q_u(i)$. Indeed, tuples avoiding both $u$ and $v$ contribute equally to the two sums, while the remaining contributions contain the factor $w_u(i)$ in $q_v(i)$ and $w_v(i)$ in $q_u(i)$, with identical remaining factors. After relabeling the vertices such that $w_1(i)\leq\ldots\leq w_i(i)$, we therefore have $q_1(i)\geq\ldots\geq q_i(i)$. Lemma~\ref{lem:weighted_rearrangement} then gives
    \begin{equation}
        \label{eq:weighted_rearrangement_affine}
        \frac{\sum_{v=1}^i q_v(i)w_v(i)^2}{\sum_{v=1}^i q_v(i)w_v(i)}\leq\frac{\sum_{v=1}^i w_v(i)^2}{\sum_{v=1}^i w_v(i)}=\frac{R_i}{W_i}.
    \end{equation}
    Suppose that the vertex arriving at time $i+1$ attaches to some $k_1,\ldots,k_m\in[i]$. Each selected old weight increases by one, while the new vertex has weight $m+\delta$. Therefore,
    \begin{equation}
        \label{eq:R_difference}
        R_{i+1}-R_i=2\sum_{r=1}^m w_{k_r}(i)+m+(m+\delta)^2.
    \end{equation}
    It follows from~\eqref{eq:marg_prop_attach_affPA} and~\eqref{eq:weighted_rearrangement_affine} that
    \begin{equation}
        \label{eq:R_conditional_bound}
        \E[R_{i+1}\mid\mathcal F_i]\leq\left(1+\frac{2m}{W_i}\right)R_i+m+(m+\delta)^2.
    \end{equation}
    Let $A_{m+1}\coloneq1$ and, for $i\geq m+1$, define recursively
    \begin{equation}\label{eq:A_definition}
        A_{i+1}\coloneq A_i\left(1+\frac{2m}{W_i}\right)=A_i\left(1+\frac{2\beta}{i-(m+1)\beta}\right).
    \end{equation}
    As $i\to\infty$, since
    \begin{equation}
        \log A_i=\sum_{j=m+1}^{i-1}\left(\frac{2\beta}{j}+\cO(j^{-2})\right)=2\beta\log i+\cO(1),
    \end{equation}
    we see that
    \begin{equation}
        \label{eq:A_asymptotics}
        A_i=\Theta(i^{2\beta}), 
    \end{equation}
    where the implicit constants depend only on $\beta$ and $m$. Now define, for $i\geq m+1$,
    \begin{equation}
        \label{eq:S_definition}
        S_i\coloneq\frac{R_i}{A_i}-(m+(m+\delta)^2)\sum_{j=m+1}^{i-1}\frac{1}{A_{j+1}}.
    \end{equation}
    By~\eqref{eq:R_conditional_bound} and~\eqref{eq:A_definition}, $(S_i)_{i\geq m+1}$ is a supermartingale. Moreover, if $k_1,\ldots,k_m\in[i]$ are the vertices selected at time $i+1$, then
    \begin{equation}
        \label{eq:S_increment}
        S_{i+1}-S_i=\frac{1}{A_{i+1}}\left(R_{i+1}-\frac{A_{i+1}}{A_i}R_i-(m+(m+\delta)^2)\right)=\frac{1}{A_{i+1}}\left(2\sum_{r=1}^m w_{k_r}(i)-\frac{2m}{W_i}R_i\right),
    \end{equation}
    using~\eqref{eq:A_definition} and~\eqref{eq:R_difference} in the last step. A vertex can gain at most one edge at each step, so $\deg_i(v)\leq i-1$ and therefore $\max_{v\in[i]}w_v(i)\leq Ci$ for some constant $C>0$. Since $R_i/W_i\leq\max_{v\in[i]}w_v(i)$, both terms inside the second parentheses in~\eqref{eq:S_increment} lie between $0$ and $2m\max_{v\in[i]}w_v(i)$. Hence, together with~\eqref{eq:A_asymptotics},
    \begin{equation}
        \label{eq:S_increment_bound}
        |S_{i+1}-S_i|\leq\frac{2m}{A_{i+1}}\max_{v\in[i]}w_v(i)\leq Ci^{1-2\beta}.
    \end{equation}
    Squaring the right hand side of~\eqref{eq:S_increment_bound} and summing over $i$, we derive
    \begin{equation}
        \label{eq:variance_proxy}
        \sum_{i=m+1}^{n-1}C^2i^{2-4\beta}=
        \begin{cases}
            \cO(n^{3-4\beta}), & \beta<3/4,\\
            \cO(\log n), & \beta=3/4,\\
            \cO(1), & \beta>3/4.
        \end{cases}
    \end{equation}
    For all sufficiently large $n$, the event $M_n>n^\alpha$ implies
    \begin{equation}
        R_n\geq(M_n+\delta)^2>(n^\alpha+\delta)^2=(1+o(1))n^{2\alpha}.
    \end{equation}
    On the other hand, \eqref{eq:A_asymptotics} and $2\alpha>\max\{1,2\beta\}$ yield
    \begin{equation}
        |S_{m+1}|+(m+(m+\delta)^2)\sum_{i=m+1}^{n-1}\frac{1}{A_{i+1}}=\cO\left(1+\sum_{i=m+1}^{n-1}i^{-2\beta}\right)=o(n^{2\alpha-2\beta}).
    \end{equation}
    Thus there exists a constant $c_0>0$ such that, for all sufficiently large $n$,
    \begin{equation}
        \label{eq:event_inclusion}
        \{M_n>n^\alpha\}\subseteq\{S_n-S_{m+1}>c_0n^{2\alpha-2\beta}\}.
    \end{equation}
    Applying the Azuma-Hoeffding inequality to the supermartingale $(S_i)_{i\geq m+1}$, and using~\eqref{eq:S_increment_bound}, we obtain
    \begin{equation}
        \prob(M_n>n^\alpha)\leq\exp\left(-\frac{c_0^2n^{4\alpha-4\beta}}{2\sum_{i=m+1}^{n-1}C^2i^{2-4\beta}}\right).
    \end{equation}
    Set $\eta\coloneq2(\alpha-\max\{3/4,\beta\})>0$. By~\eqref{eq:variance_proxy}, there exist constants $c,c'>0$ such that for all sufficiently large $n$,
    \begin{equation}
        \frac{c_0^2n^{4\alpha-4\beta}}{2\sum_{i=m+1}^{n-1}C^2i^{2-4\beta}}\geq c'\frac{n^{2\eta}}{\log n}\geq cn^\eta.
    \end{equation}
    Hence, for all sufficiently large $n$, we conclude
    \[
        \prob(M_n>n^\alpha)\leq\exp(-cn^\eta).\qedhere
    \]
\end{proof}

We now collect further estimates and notation used in the first- and second-moment arguments in Sections~\ref{sec:exp_PA} and~\ref{sec:fluc_PA}. By Corollary~\ref{cor:size_cc}, it suffices to consider the number of vertices in the unique nontrivial chain component in the essential graph of the preferential attachment model, and by Proposition~\ref{prop:rec_dag_eg}, the chain component grows if and only if the $m$ parents of a new vertex belong to the chain component and form a clique in the skeleton of the graph. The growth probability of the chain component is thus determined by the attachment weights of its $m$-cliques and a normalization factor.
We now introduce the corresponding notation, and establish estimates for the normalization factor as well as the probabilities that specified vertices are selected.

Let $i\geq m+1$. As in the proof of Proposition~\ref{prop:max_degree_affine}, we consider the graph $A_i^{(m)}$ and recall, for $v\in[i]$,
\begin{equation}
    w_v(i)=\deg_i(v)+\delta,\qquad W_i=\sum_{v=1}^i w_v(i)=(2m+\delta)i-m(m+1).
\end{equation}
Since every vertex has degree at least $m$, the weights satisfy $w_v(i)\geq m+\delta>0$. Let $\cC_i$ denote the unique nontrivial chain component of the essential graph of $A_i^{(m)}$, set $C_i\coloneq|\cC_i|$, and let $\mathcal{K}_m(\cC_i)$ be the set of all $m$-cliques contained in $\cC_i$. For $K\in\mathcal{K}_m(\cC_i)$, we write for the attachment weights of the $m$-cliques in the chain component
\begin{equation}
    \label{eq:def_z_k_Z}
    z_K(i)\coloneq\prod_{v\in K}w_v(i),\qquad Z_i\coloneq\sum_{K\in\mathcal{K}_m(\cC_i)}z_K(i).
\end{equation}
To express the attachment probabilities, for $A\subseteq[i]$ and $0\leq r\leq m$, define
\begin{equation}
    H_{i,A}^{(r)}\coloneq\sum_{\substack{(v_1,\ldots,v_r)\in A^r\\v_1,\ldots,v_r\ \mathrm{distinct}}}\prod_{j=1}^r w_{v_j}(i),
\end{equation}
where $H_{i,A}^{(0)}\coloneq1$, and abbreviate $H_i^{(m)}\coloneq H_{i,[i]}^{(m)}$. Recall $P_{i+1}$ denotes the parent set chosen in step $i+1$. Then the attachment law gives, for every $P\subseteq[i]$ with $|P|=m$,
\begin{equation}
    \label{eq_pa_parent_probability}
    \prob\left(P_{i+1}=P\mid A_i^{(m)}\right)=\frac{m!\prod_{v\in P}w_v(i)}{H_i^{(m)}}.
\end{equation}
Since vertex $i+1$ belongs to $\cC_{i+1}$ if and only if $P_{i+1}\in\mathcal{K}_m(\cC_i)$, we obtain
\begin{equation}
    \label{eq_pa_chain_increment}
    \prob\left(i+1\in\cC_{i+1}\mid A_i^{(m)}\right)=\frac{m!Z_i}{H_i^{(m)}}.
\end{equation}
This identity will allow us to transfer moment estimates for $Z_i$ to estimates for the chain component size $C_i$.

Recall $\beta$ from~\eqref{eq:def_beta} and define, for $i\geq m+1$ and $\alpha\in(\max\{3/4,\beta\},1)$, the following event controlling the maximum degree
\begin{equation}
    \label{eq:def_good_event}
    B_i\coloneq\left\{\max_{v\in[i]}\deg_i(v)\leq i^\alpha\right\}.
\end{equation}
We use this as a good event to handle untypically large degrees. More precisely, by Proposition~\ref{prop:max_degree_affine}, there exist constants $c,\eta>0$, depending only on $m$, $\delta$, and $\alpha$, such that 
\begin{equation}\label{eq_pa_good_event}
 \prob(B_i)\geq 1- \exp(-ci^\eta), 
\end{equation}
for sufficiently large $i$. Controlling the maximum degree with the event $B_i$, we compare in the following lemma the attachment normalization with a corresponding expression when sampling according to the weights independently.
\begin{lemma}
    \label{lemma:pa_attach_normaliz}
    For every $i\geq m+1$, almost surely,
    \begin{equation}
        \label{eq_pa_H_relative_bounds}
        1-\binom{m}{2}\frac{\max_{v\in[i]}w_v(i)}{W_i}\leq\frac{H_i^{(m)}}{W_i^m}\leq1.
    \end{equation}
    In particular, for fixed $\alpha\in(\max\{3/4,\beta\},1)$ and for all sufficiently large $i$, we have on the event $B_i$ from~\eqref{eq:def_good_event},
    \begin{equation}\label{eq_pa_H_bounds}
        \frac12W_i^m\leq H_i^{(m)}\leq W_i^m.
    \end{equation}
\end{lemma}
\begin{proof}
    Conditionally on $A_i^{(m)}$, let $X_1,\ldots,X_m$ be independent with $\prob(X_j=v\mid A_i^{(m)})=w_v(i)/W_i$ for $j\in[m]$ and $v\in[i]$. Then
    \begin{equation}
        \frac{H_i^{(m)}}{W_i^m}=\prob\big(X_1,\ldots,X_m\text{ are distinct}\,\big|\,A_i^{(m)}\big).
    \end{equation}
    The upper bound in~\eqref{eq_pa_H_relative_bounds} is immediate. For the lower bound, a union bound gives
    \begin{equation}
        \label{eq:H_W_ineq}
        1-\frac{H_i^{(m)}}{W_i^m}\leq\binom{m}{2}\sum_{v=1}^i\left(\frac{w_v(i)}{W_i}\right)^2\leq\binom{m}{2}\frac{\max_{v\in[i]}w_v(i)}{W_i}.
    \end{equation}
    On $B_i$, we have $\max_{v\in[i]}w_v(i)\leq i^\alpha+|\delta|$. Since $W_i=\Theta(i)$ as $i\to\infty$ and $\alpha<1$, it follows that, on $B_i$, $(i^\alpha+|\delta|)/W_i=O(i^{\alpha-1})=o(1)$, and consequently the last expression in~\eqref{eq:H_W_ineq} is at most $\binom{m}{2}(i^\alpha+|\delta|)/W_i=o(1)$, proving~\eqref{eq_pa_H_bounds}.
\end{proof}

For $S\subseteq[i]$ with $|S|\leq m$ and $i\geq m+1$, we denote the inclusion probability of $S$ in the parent set $P_{i+1}$ of step $i+1$ by
\begin{equation}
    \label{eq:def_pi_i}
    \pi_i(S)\coloneq\prob\left(S\subseteq P_{i+1}\mid A_i^{(m)}\right).
\end{equation}
Using Lemma~\ref{lemma:pa_attach_normaliz}, the next lemma controls, on the event $B_i$, the simultaneous weight increments of specified vertices. In Sections~\ref{sec:exp_PA} and~\ref{sec:fluc_PA}, its general bound will be used for terms involving several selected vertices, while a more precise singleton estimate will be used to identify the leading term in a conditional moment recursion for $Z_i$ from \eqref{eq:def_z_k_Z}.
\begin{lemma}
    \label{lemma:pa_inclusion_prob}
    Fix $\alpha\in(\max\{3/4,\beta\},1)$. For all sufficiently large $i$, on the event $B_i$ from~\eqref{eq:def_good_event},
    \begin{equation}
        \label{eq_pa_inclusion_general}
        \pi_i(S)\leq2m!\frac{\prod_{v\in S}w_v(i)}{W_i^r},
    \end{equation}
    uniformly over all $S\subseteq[i]$ with $|S|\eqcolon r\leq m$, and
    \begin{equation}
        \label{eq_pa_inclusion_single}
        \frac{mw_v(i)}{W_i}\left(1-\binom{m}{2}\frac{i^\alpha+|\delta|}{W_i}\right)\leq\pi_i(\{v\})\leq\frac{mw_v(i)}{W_i}\left(1+2\binom{m}{2}\frac{i^\alpha+|\delta|}{W_i}\right)
    \end{equation}
    uniformly over $v\in[i]$.
\end{lemma}
\begin{proof}
    For $S\subseteq[i]$ with $r=|S|\leq m$, summing~\eqref{eq_pa_parent_probability} over all parent sets containing $S$ gives
    \begin{equation}
        \label{eq:pa_inclusion_exact}
        \pi_i(S)=\frac{(m)_r\left(\prod_{v\in S}w_v(i)\right)H_{i,[i]\setminus S}^{(m-r)}}{H_i^{(m)}},
    \end{equation}
    where $(m)_r\coloneq m!/(m-r)!$, since each unordered choice of the remaining $m-r$ vertices is counted $(m-r)!$ times in $H_{i,[i]\setminus S}^{(m-r)}$. Since $H_{i,[i]\setminus S}^{(m-r)}\leq W_i^{m-r}$, the second part of Lemma~\ref{lemma:pa_attach_normaliz} yields, on $B_i$ and for all sufficiently large $i$,
    \begin{equation}
        \pi_i(S)\leq2(m)_r\frac{\prod_{v\in S}w_v(i)}{W_i^r}\leq2m!\frac{\prod_{v\in S}w_v(i)}{W_i^r}.
    \end{equation}
    This proves~\eqref{eq_pa_inclusion_general}. For the upper bound in~\eqref{eq_pa_inclusion_single}, we apply $H_{i,[i]\setminus\{v\}}^{(m-1)}\leq W_i^{m-1}$ and the first part of Lemma~\ref{lemma:pa_attach_normaliz} on~\eqref{eq:pa_inclusion_exact}. On $B_i$, for all sufficiently large $i$, this yields
    \begin{equation}
        \pi_i(\{v\})\leq\frac{mw_v(i)}{W_i}\left(1-\binom{m}{2}\frac{i^\alpha+|\delta|}{W_i}\right)^{-1}\leq\frac{mw_v(i)}{W_i}\left(1+2\binom{m}{2}\frac{i^\alpha+|\delta|}{W_i}\right),
    \end{equation}
    using $1/(1-x)\leq1+2x$ for $0\leq x\leq1/2$ in the second step. For the lower bound in~\eqref{eq_pa_inclusion_single}, a union bound for $m-1$ independent draws with probabilities $w_u(i)/W_i$ gives
    \begin{equation}
        \frac{H_{i,[i]\setminus\{v\}}^{(m-1)}}{W_i^{m-1}}\geq1-(m-1)\frac{w_v(i)}{W_i}-\binom{m-1}{2}\frac{\max_{u\in[i]}w_u(i)}{W_i}.
    \end{equation}
    On $B_i$, both $w_v(i)$ and $\max_{u\in[i]}w_u(i)$ are at most $i^\alpha+|\delta|$. Since $m-1+\binom{m-1}{2}=\binom{m}{2}$, we obtain
    \begin{equation}
        \frac{H_{i,[i]\setminus\{v\}}^{(m-1)}}{W_i^{m-1}}\geq1-\binom{m}{2}\frac{i^\alpha+|\delta|}{W_i}.
    \end{equation}
    Together with $H_i^{(m)}\leq W_i^m$ from Lemma~\ref{lemma:pa_attach_normaliz} and \eqref{eq:pa_inclusion_exact}, this implies
    \[
        \pi_i(\{v\})\geq\frac{mw_v(i)}{W_i}\left(1-\binom{m}{2}\frac{i^\alpha+|\delta|}{W_i}\right).\qedhere
    \]
\end{proof}

\section{Expectation of Markov equivalence class sizes for preferential attachment}
\label{sec:exp_PA}

In this section, we prove Theorem~\ref{theo:exp_mec}\ref{theo:exp_mec_b} using the notation and estimates from Section~\ref{sec:prelim_PA}. For $m\geq 2$, $n\geq m+1$, and $\delta>-m$, recall the unique nontrivial chain component $\cC_n$ of the essential graph of $A_n^{(m)}$, and set $C_n\coloneq|\cC_n|$. By Corollary~\ref{cor:size_cc}, it suffices to consider the expectation of $C_n$, and by~\eqref{eq_pa_chain_increment},
\begin{equation}\label{eq_pa_chain_expectation}
    \E[C_n]=m+1+\sum_{i=m+1}^{n-1}\E\left[\frac{m!Z_i}{H_i^{(m)}}\right].
\end{equation}
We establish matching upper and lower bounds on $\E[Z_i]$ for large $i\geq m+1$ by deriving suitable recursions. Together with the estimates for the normalization term, these bounds will determine the order of the attachment probabilities in this sum. We start with the upper bound.

\begin{lemma}
    \label{lem_pa_Z_upper}
    There exists a constant $C>0$, depending only on $m$ and $\delta$, such that
    \begin{equation}
        \E[Z_i]\leq Ci^{m\beta}
    \end{equation}
    for every $i\geq m+1$.
\end{lemma}
\begin{proof}
    Choose $\alpha=(1+\max\{3/4,\beta\})/2$ and recall the event $B_i$ from~\eqref{eq:def_good_event} for all $i\geq m+1$. The estimates below involving $B_i$ apply for all sufficiently large $i$. We express $\E[Z_{i+1}]$ through $\E[Z_i]$ by estimating separately the increase in the weights of cliques that already exist at step $i$, i.e. the cliques in $\mathcal{K}_m(\cC_i)$, and the contribution of cliques newly added at step $i+1$. Recall the notation in~\eqref{eq:def_z_k_Z} and~\eqref{eq:def_pi_i}. For $K\in\mathcal{K}_m(\cC_i)$, its updated weight at step $i+1$ equals
    \begin{equation}
        z_K(i+1)=\sum_{S\subseteq K}\ind_{\{S\subseteq P_{i+1}\}}\prod_{u\in K\setminus S}w_u(i),
    \end{equation}
    and consequently,
    \begin{equation}
        \label{eq:dif_z_k_expansion}
        \E\left[z_K(i+1)-z_K(i)\mid A_i^{(m)}\right]=\sum_{\emptyset\neq S\subseteq K}\pi_i(S)\prod_{u\in K\setminus S}w_u(i).
    \end{equation}
    By the singleton bound in Lemma~\ref{lemma:pa_inclusion_prob}, on $B_i$,
    \begin{equation}
        \sum_{v\in K}\pi_i(\{v\})\prod_{u\in K\setminus\{v\}}w_u(i)\leq z_K(i)\left(\frac{m^2}{W_i}+m^3(m-1)\frac{i^\alpha+|\delta|}{W_i^2}\right),
    \end{equation}
    while the remaining terms contribute
    \begin{equation}
        \sum_{\substack{S\subseteq K\\|S|\geq2}}\pi_i(S)\prod_{u\in K\setminus S}w_u(i)\leq2m!z_K(i)\sum_{r=2}^m\binom{m}{r}\frac{1}{W_i^r}\leq\frac{2m!z_K(i)}{W_i^2}\sum_{r=2}^m\binom{m}{r}\frac{1}{((m+1)(m+\delta))^{r-2}},
    \end{equation}
    where we used $W_i\geq W_{m+1}=(m+1)(m+\delta)>0$. Therefore, we can bound
    \begin{equation}
        \label{eq_pa_existing_clique_upper}
        \begin{split}
            &\sum_{K\in\mathcal{K}_m(\cC_i)}\E\left[z_K(i+1)-z_K(i)\mid A_i^{(m)}\right]\\
            &\leq Z_i\left(\frac{m^2}{W_i}+m^3(m-1)\frac{i^\alpha+|\delta|}{W_i^2}+\frac{2m!\sum_{r=2}^m\binom{m}{r}((m+1)(m+\delta))^{-r+2}}{W_i^2}\right)
        \end{split}
    \end{equation}
    on the event $B_i$. If $P_{i+1}=P\in\mathcal{K}_m(\cC_i)$, then exactly $m$ new $m$-cliques enter the chain component, and the sum of their weights at time $i+1$ is
    \begin{equation}
        N(P)\coloneq(m+\delta)\sum_{v\in P}\prod_{u\in P\setminus\{v\}}(w_u(i)+1)\leq m(m+\delta)(2(i^\alpha+|\delta|))^{m-1}
    \end{equation}
    on $B_i$, since $w_u(i)\leq i^\alpha+|\delta|$ there. By~\eqref{eq_pa_parent_probability} and Lemma~\ref{lemma:pa_attach_normaliz}, their expected contribution is at most
    \begin{equation}
        \label{eq_pa_new_clique_upper}
        \sum_{P\in\mathcal{K}_m(\cC_i)}\frac{m!z_P(i)}{H_i^{(m)}}N(P)\leq2^m m\,m!(m+\delta)\frac{(i^\alpha+|\delta|)^{m-1}}{W_i^m}Z_i.
    \end{equation}
    Combining the two contributions yields, on $B_i$,
    \begin{equation}
        \label{eq_pa_Z_upper_conditional}
        \E[Z_{i+1}\mid A_i^{(m)}]\leq\left(1+\frac{m^2}{W_i}+\eps_i\right)Z_i,
    \end{equation}
    where
    \begin{equation}
        \eps_i\coloneq m^3(m-1)\frac{i^\alpha+|\delta|}{W_i^2}+\frac{2m!\sum_{r=2}^m\binom{m}{r}((m+1)(m+\delta))^{-r+2}}{W_i^2}+2^m m\,m!(m+\delta)\frac{(i^\alpha+|\delta|)^{m-1}}{W_i^m}.
    \end{equation}
    Since $W_i=\Theta(i)$ as $i\to\infty$, we have $\eps_i=O\left(i^{\alpha-2}+i^{-2}+i^{(m-1)\alpha-m}\right)$, and with $\alpha<1$ it follows that
    \begin{equation}
        \label{eq_pa_epsilon_summable}
        \sum_{i=m+1}^\infty\eps_i<\infty.
    \end{equation}
    To control the contribution from $B_i^c$, note that at most $m$ new $m$-cliques are created at each step and every weight is of order $O(i)$. Hence, deterministically,
    \begin{equation}
        \label{eq_pa_Z_deterministic}
        Z_i\leq di^{m+1},    
    \end{equation}
    for some constant $d>0$ depending only on $m$ and $\delta$. Together with~\eqref{eq_pa_good_event}, this gives $\E[Z_{i+1}\ind_{B_i^c}]\leq r_i$, where $r_i\coloneq d(i+1)^{m+1}\exp(-ci^\eta)$ for suitable constants $c,\eta>0$ (depending only on $m$, $\delta$, and $\alpha$), and all sufficiently large $i$. Taking expectations in~\eqref{eq_pa_Z_upper_conditional} and adding this contribution yields the recursion
    \begin{equation}\label{eq_pa_Z_upper_recursion}
        \E[Z_{i+1}]=\E[Z_{i+1}\ind_{B_i}]+\E[Z_{i+1}\ind_{B_i^c}]\leq\left(1+\frac{m^2}{W_i}+\eps_i\right)\E[Z_i]+r_i.
    \end{equation}
    To normalize the leading term, for $i\geq m+1$, define
    \begin{equation}
        \label{eq_pa_ai_definition}
        a_{m+1}\coloneq1,\quad a_{i+1}\coloneq\left(1+\frac{m^2}{W_i}\right)a_i.
    \end{equation}
    Since $1+m^2/W_i=(i-\beta)/(i-(m+1)\beta)$,
    \begin{equation}
        \label{eq_pa_ai_asymptotic}
        a_i=\prod_{j=m+1}^{i-1}\frac{j-\beta}{j-(m+1)\beta}=\frac{\Gamma(i-\beta)}{\Gamma(m+1-\beta)}\frac{\Gamma((m+1)(1-\beta))}{\Gamma(i-(m+1)\beta)}=\Theta(i^{m\beta}),
    \end{equation}
    as $i\to\infty$, using $\Gamma(i+x)\sim\Gamma(i)i^x$ for $x\in\mathbb C$ and the Gamma function $\Gamma$. Dividing~\eqref{eq_pa_Z_upper_recursion} by $a_{i+1}$ gives
    \begin{equation}
        \frac{\E[Z_{i+1}]}{a_{i+1}}\leq\left(1+\frac{\eps_i}{1+m^2/W_i}\right)\frac{\E[Z_i]}{a_i}+\frac{r_i}{a_{i+1}}.
    \end{equation}
    Both $\sum_i\eps_i/(1+m^2/W_i)$ and $\sum_i r_i/a_{i+1}$ are finite by~\eqref{eq_pa_epsilon_summable} and~\eqref{eq_pa_ai_asymptotic}, where the sums start from a sufficiently large index $i$. Iterating from a sufficiently large fixed index and absorbing the finitely many earlier indices therefore gives
    \begin{equation}
        \sup_{i\geq m+1}\frac{\E[Z_i]}{a_i}<\infty.
    \end{equation}
    The claim follows from~\eqref{eq_pa_ai_asymptotic}. Since $\alpha$ is a function of $m$ and $\delta$, we can choose the resulting constant $C>0$ such that it depends only on these parameters.
\end{proof}

The matching lower bound ensures that the growth rates obtained from the upper estimate are attained. For its proof, it suffices to track the weight of the initial $m$-clique $\{1,\ldots,m\}$ in the chain component.

\begin{lemma}
    \label{lem_pa_Z_lower}
    There exists a constant $D>0$, depending only on $m$ and $\delta$, such that
    \begin{equation}
        \E[Z_i]\geq Di^{m\beta}
    \end{equation}
    for every $i\geq m+1$.
\end{lemma}
\begin{proof}
    Use the same choice of $\alpha$ and the event $B_i$ for $i\geq m+1$ as in the proof of Lemma~\ref{lem_pa_Z_upper}. Set $K_0\coloneq\{1,\ldots,m\}$. Since this initial clique remains in $\cC_i$, we have $Z_i\geq z_{K_0}(i)$ for every $i\geq m+1$, and it therefore suffices to establish the lower bound for $\E[z_{K_0}(i)]$. To this end, we express $\E[z_{K_0}(i+1)]$ through $\E[z_{K_0}(i)]$ and estimate the increase in the weight of $K_0$. Since all summands in~\eqref{eq:dif_z_k_expansion} are nonnegative, retaining only the singleton contributions for $K_0$ and applying the lower bound in~\eqref{eq_pa_inclusion_single}, we obtain
    \begin{equation}
        \sum_{v\in K_0}\pi_i(\{v\})\prod_{u\in K_0\setminus\{v\}}w_u(i)\geq z_{K_0}(i)\left(\frac{m^2}{W_i}-\frac{m^3(m-1)}{2}\frac{i^\alpha+|\delta|}{W_i^2}\right)
    \end{equation}
    on $B_i$ for all sufficiently large $i$. Consequently, on $B_i$,
    \begin{equation}\label{eq_pa_Z_lower_conditional}
        \E[z_{K_0}(i+1)\mid A_i^{(m)}]\geq\left(1+\frac{m^2}{W_i}-d_i\right)z_{K_0}(i),\quad d_i\coloneq\frac{m^3(m-1)}{2}\frac{i^\alpha+|\delta|}{W_i^2}.
    \end{equation}
    Since $W_i=\Theta(i)$ as $i\to\infty$ and $\alpha<1$, we have $d_i=O(i^{\alpha-2})$ and consequently $\sum_{i=m+1}^\infty d_i<\infty$. For all sufficiently large $i$, the coefficient $1+m^2/W_i-d_i$ is positive. Splitting the expectation over $B_i$ and $B_i^c$ and using $z_{K_0}(i+1)\geq0$, we obtain
    \begin{equation}
        \begin{split}
            \E[z_{K_0}(i+1)]=\E[z_{K_0}(i+1)\ind_{B_i}]+\E[z_{K_0}(i+1)\ind_{B_i^c}]&\geq\E\left[\ind_{B_i}\E[z_{K_0}(i+1)\mid A_i^{(m)}]\right]\\
        &\geq\left(1+\frac{m^2}{W_i}-d_i\right)
        \left(\E[z_{K_0}(i)]-\E[z_{K_0}(i)\ind_{B_i^c}]\right),
        \end{split}
    \end{equation}
    where we used that $B_i$ is determined by $A_i^{(m)}$ and applied~\eqref{eq_pa_Z_lower_conditional} on $B_i$. Since every weight is at most $(1+|\delta|)i$, we have $z_{K_0}(i)\leq(1+|\delta|)^mi^m$. Thus~\eqref{eq_pa_good_event} gives
    \begin{equation}
        \E[z_{K_0}(i)\ind_{B_i^c}]\leq(1+|\delta|)^mi^m\prob(B_i^c)\leq(1+|\delta|)^mi^m\exp(-ci^\eta)
    \end{equation}
    for all sufficiently large $i$, and we conclude that
    \begin{equation}
        \label{eq_pa_Z_lower_recursion}
        \E[z_{K_0}(i+1)]\geq\left(1+\frac{m^2}{W_i}-d_i\right)\E[z_{K_0}(i)]-r_i,
    \end{equation}
    where
    \begin{equation}
        r_i\coloneq(1+|\delta|)^m\left(1+\frac{m^2}{W_i}\right)i^m\exp(-ci^\eta).
    \end{equation}
    Dividing~\eqref{eq_pa_Z_lower_recursion} by the normalization from~\eqref{eq_pa_ai_definition} yields
    \begin{equation}
        \label{eq_pa_normalized_lower_recursion}
        \frac{\E[z_{K_0}(i+1)]}{a_{i+1}}\geq\left(1-\frac{d_i}{1+m^2/W_i}\right)\frac{\E[z_{K_0}(i)]}{a_i}-\frac{r_i}{a_{i+1}}.
    \end{equation}
    Choose $N$ sufficiently large so that this recursion holds,  and $d_i/(1+m^2/W_i)\leq \frac{1}{2}$ for every $i\geq N$. Since $\sum_i d_i<\infty$, we see that
    \begin{equation}
        p_N\coloneq\prod_{i=N}^\infty\left(1-\frac{d_i}{1+m^2/W_i}\right)>0 
    \end{equation}
    satisfies $p_N\rightarrow1$ as $N \rightarrow \infty$. The deterministic lower bound $z_{K_0}(i)\geq(m+\delta)^m>0$ and~\eqref{eq_pa_ai_asymptotic} imply
    \begin{equation}
        \frac{\E[z_{K_0}(N)]}{a_N}\geq c_0N^{-m\beta}
    \end{equation}
    for some constant $c_0>0$ depending only on $m$ and $\delta$. Since~\eqref{eq_pa_ai_definition} and~\eqref{eq_pa_ai_asymptotic} give, as $i\to\infty$, $r_i/a_{i+1}=O(i^{m(1-\beta)}\exp(-ci^\eta))$, we have $\sum_{i=N}^\infty r_i/a_{i+1}=o(N^{-m\beta})$, where the implicit constant depends only on $m$ and $\delta$. Together with $p_N\to1$, this allows us to increase $N$ so that
    \begin{equation}
        \sum_{i=N}^\infty\frac{r_i}{a_{i+1}}\leq\frac{p_N\E[z_{K_0}(N)]}{2a_N}.
    \end{equation}
    All factors in the product defining $p_N$ lie in $[1/2,1]$. Iterating~\eqref{eq_pa_normalized_lower_recursion} therefore gives, for every $i\geq N$,
    \begin{equation}
        \frac{\E[z_{K_0}(i)]}{a_i}\geq\frac{\E[z_{K_0}(N)]}{a_N}\prod_{j=N}^{i-1}\left(1-\frac{d_j}{1+m^2/W_j}\right)-\sum_{j=N}^{i-1}\frac{r_j}{a_{j+1}}\geq\frac{p_N\E[z_{K_0}(N)]}{2a_N}>0.
    \end{equation}
    By~\eqref{eq_pa_ai_asymptotic} and $Z_i\geq z_{K_0}(i)$, this proves $\E[Z_i]\geq Di^{m\beta}$ for $i\geq N$ and some $D>0$. Since $\E[Z_i]\geq(m+\delta)^m>0$ for every $i\geq m+1$, we may decrease $D$ if necessary so that the bound also holds for the finitely many indices $m+1\leq i<N$, concluding the proof.
\end{proof}

\begin{proof}[Proof of Theorem~\ref{theo:exp_mec}\ref{theo:exp_mec_b}]
    By~\eqref{eq_pa_chain_expectation}, for $n\geq m+1$,
    \begin{equation}
        \E[C_n]=m+1+\sum_{i=m+1}^{n-1}\E\left[\frac{m!Z_i}{H_i^{(m)}}\right].
    \end{equation}
    We therefore estimate the summands using Lemmas~\ref{lem_pa_Z_upper} and~\ref{lem_pa_Z_lower}. Use the same choice of $\alpha$ and the events $B_i$ for $i\geq m+1$ as in the proof of Lemma~\ref{lem_pa_Z_upper}. For the upper bound, Lemma~\ref{lemma:pa_attach_normaliz} gives $H_i^{(m)}\geq W_i^m/2$ on $B_i$ for all sufficiently large $i$. On $B_i^c$, we use $m!Z_i/H_i^{(m)}\leq1$, noting that this ratio is a conditional probability by~\eqref{eq_pa_chain_increment}. Thus,
    \begin{equation}
        \begin{aligned}
            \E\left[\frac{m!Z_i}{H_i^{(m)}}\right]=\E\left[\frac{m!Z_i}{H_i^{(m)}}\ind_{B_i}\right]+\E\left[\frac{m!Z_i}{H_i^{(m)}}\ind_{B_i^c}\right]\leq\frac{2m!}{W_i^m}\E[Z_i]+\prob(B_i^c)\leq Ci^{-m(1-\beta)},
        \end{aligned}
    \end{equation}
    for some constant $C>0$. The last inequality follows from Lemma~\ref{lem_pa_Z_upper}, $W_i=\Theta(i)$ as $i\to\infty$, and~\eqref{eq_pa_good_event}. For the lower bound, the first part of Lemma~\ref{lemma:pa_attach_normaliz}, Lemma~\ref{lem_pa_Z_lower}, and $W_i=\Theta(i)$ yield
    \begin{equation}
        \E\left[\frac{m!Z_i}{H_i^{(m)}}\right]\geq\frac{m!\E[Z_i]}{W_i^m}\geq Di^{-m(1-\beta)},
    \end{equation}
    for some constant $D>0$. Enlarging $C$ and decreasing $D$ to cover the finitely many initial indices, both bounds hold for every $i\geq m+1$. Substituting into~\eqref{eq_pa_chain_expectation} gives
    \begin{equation}
        m+1+D\sum_{i=m+1}^{n-1}i^{-m(1-\beta)}\leq\E[C_n]\leq m+1+C\sum_{i=m+1}^{n-1}i^{-m(1-\beta)}.
    \end{equation}
    Estimating the sum, we obtain
    \begin{equation}
        \E[C_n]=
        \begin{cases}
            O(1), & m(1-\beta)>1,\\
            \Theta(\log n), & m(1-\beta)=1,\\
            \Theta\left(n^{1-m(1-\beta)}\right), & m(1-\beta)<1.
        \end{cases}
    \end{equation}
    Finally, Corollary~\ref{cor:size_cc} together with $C_n\geq m+1$ implies $m!C_n\leq M(A_n^{(m)})\leq m!mC_n$, and taking expectations transfers these bounds to $\E[M(A_n^{(m)})]$, proving the claim.
\end{proof}

\section{Fluctuations of Markov equivalence class sizes for preferential attachment}
\label{sec:fluc_PA}

Fix $m\geq 2$, and $\delta>-m$. In this section, we prove Theorem~\ref{theo:fluc_mec}\ref{theo:fluc_mec_b} by establishing a second-moment bound for the total clique weight $Z_i$ in the unique nontrivial chain component of the essential graph of $A_i^{(m)}$ for $i\geq m+1$, and transferring the bound to the chain component size $C_i$. We use the notation from Sections~\ref{sec:prelim_PA} and~\ref{sec:exp_PA}, set $\alpha=(1+\max\{3/4,\beta\})/2$ with $\beta$ as in~\eqref{eq:def_beta}, and use the event $B_i$ from~\eqref{eq:def_good_event}. The following lemma bounds the second moment of $Z_i$ by a constant multiple of the square of its first moment.

\begin{lemma}
    \label{lem_pa_Z_second_moment}
    There exists a constant $C>0$, depending only on $m$ and $\delta$, such that
    \begin{equation}
        \E[Z_i^2]\leq Ci^{2m\beta}
    \end{equation}
    for every $i\geq m+1$.
\end{lemma}
\begin{proof}
    We prove the bound by constructing an auxiliary quantity $Y_i\geq Z_i^2$ for $i\geq m+1$. Note that in the expansion of $Z_i^2$, vertices shared by two cliques contribute squared weights, and a direct estimate of their increments from step $i$ to $i+1$ using Lemma~\ref{lemma:pa_inclusion_prob} does not yield summable error bounds. We therefore replace the squares by rising factorials in $Y_i$. As in the proof of Lemma~\ref{lem_pa_Z_upper}, we normalize the recursion for $\E[Y_i]$ by a sequence $a_i^2 = \Theta(i^{2m\beta})$ as $i\to\infty$ to control the accumulated error and to obtain $\E[Y_i] = O(i^{2m\beta})$, where the implicit constants only depend on $m$ and $\beta$. For $x>0$, set $x^{\overline0}\coloneq1$, $x^{\overline1}\coloneq x$, and $x^{\overline2}\coloneq x(x+1)$. Clearly, these quantities satisfy
    \begin{equation}
        \label{eq_pa_rising_factorial_identity}
        \frac{(x+1)^{\overline r}}{x^{\overline r}}=1+\frac{r}{x},\quad r\in\{0,1,2\}.
    \end{equation}
    For $i\geq m+1$, $K,L\in\mathcal{K}_m(\cC_i)$, and $v\in[i]$, we define
    \begin{equation}
        r_v(K,L)\coloneq\ind_{\{v\in K\}}+\ind_{\{v\in L\}},\quad\Phi_i(K,L)\coloneq\prod_{v=1}^i w_v(i)^{\overline{r_v(K,L)}}=z_K(i)z_L(i)\prod_{v\in K\cap L}\left(1+\frac1{w_v(i)}\right),
    \end{equation}
    and let
    \begin{equation}
        \label{eq_pa_pair_potential}
        Y_i\coloneq\sum_{K,L\in\mathcal{K}_m(\cC_i)}\Phi_i(K,L),
    \end{equation}
    where the sum is over ordered pairs. Since $w_v(i)\geq m+\delta$ and $|K\cap L|\leq m$,
    \begin{equation}
        \label{eq_pa_Z2_Y}
        Z_i^2\leq Y_i\leq\left(1+\frac1{m+\delta}\right)^mZ_i^2.
    \end{equation}
    We first consider the weight increment from step $i$ to $i+1$ of pairs of cliques in the chain component that already exist at step $i$. For $K,L\in\mathcal{K}_m(\cC_i)$, using ~\eqref{eq_pa_rising_factorial_identity}, we have
    \begin{equation}
        \label{eq_pa_pair_expansion}
        \frac{\E[\Phi_{i+1}(K,L)\mid A_i^{(m)}]}{\Phi_i(K,L)}=1+\sum_{\substack{\emptyset\neq S\subseteq K\cup L\\|S|\leq m}}\pi_i(S)\prod_{v\in S}\frac{r_v(K,L)}{w_v(i)}.
    \end{equation}
    Similar to the proof of Lemma~\ref{lem_pa_Z_upper}, we separately bound the summands on the right-hand side with $|S|=1$ and $|S|>1$ for all sufficiently large $i$. By the second part of Lemma~\ref{lemma:pa_inclusion_prob} and $\sum_{v\in[i]} r_v(K,L)=2m$, on the event $B_i$,
    \begin{equation}
        \sum_{v\in K\cup L}\frac{r_v(K,L)}{w_v(i)}\pi_i(\{v\})\leq\frac{2m^2}{W_i}+2m^3(m-1)\frac{i^\alpha+|\delta|}{W_i^2}.
    \end{equation}
    For the remaining terms, $r_v(K,L)\leq2$, $|K\cup L|\leq2m$, and the first part of Lemma~\ref{lemma:pa_inclusion_prob} yield, on $B_i$, 
    \begin{equation}
        \sum_{\substack{S\subseteq K\cup L\\2\leq|S|\leq m}}\pi_i(S)\prod_{v\in S}\frac{r_v(K,L)}{w_v(i)}\leq2m!\sum_{r=2}^m2^r\binom{2m}{r}\frac1{W_i^r}\leq\frac{\kappa_{\mathrm{old}}}{W_i^2}  
    \end{equation}
    for a constant $\kappa_{\mathrm{old}}>0$ depending only on $m$ and $\delta$. Here, we used that $W_i\geq(m+1)(m+\delta)>0$. Consequently, for all sufficiently large $i$,
    \begin{equation}
        \label{eq_pa_old_old_pairs}
        \E[\Phi_{i+1}(K,L)\mid A_i^{(m)}]\leq\Phi_i(K,L)\left(1+\frac{2m^2}{W_i}+2m^3(m-1)\frac{i^\alpha+|\delta|}{W_i^2}+\frac{\kappa_{\mathrm{old}}}{W_i^2}\right).
    \end{equation}
    Recall that $P_{i+1}$ denotes the parent set at step $i+1$. To estimate pairs involving new cliques, suppose that $P_{i+1}=P=\{v_1,\ldots,v_m\}\in\mathcal{K}_m(\cC_i)$, and write
    \begin{equation}
        N_j\coloneq\{i+1\}\cup(P\setminus\{v_j\}),\quad \text{and} \quad p_j(P)\coloneq\prod_{u\in P\setminus\{v_j\}}w_u(i),\quad j\in[m].
    \end{equation}
    For every vertex weight $w\geq m+\delta$ with respect to the graph at step $i$, we have $w+1\leq(1+2/(m+\delta))w$ and $(w+1)(w+2)\leq(1+2/(m+\delta))^2w^2$. The new vertex $i+1$ has initial weight $m+\delta$. Counting the respective vertex multiplicities and applying the bounds above gives, for $L\in\mathcal{K}_m(\cC_i)$,
    \begin{equation}
        \label{eq_pa_new_old_pointwise}
        \begin{aligned}
               \Phi_{i+1}(N_j,L)&\leq(m+\delta)\Big(1+\frac{2}{m+\delta}\Big)^{2m-1}p_j(P)z_L(i),\\
               \Phi_{i+1}(N_j,N_k)&\leq(m+\delta)(m+\delta+1)\Big(1+\frac{2}{m+\delta}\Big)^{2m-2}p_j(P)p_k(P).
        \end{aligned}
    \end{equation}
    Note that on the event $B_i$, we have $p_j(P)\leq(i^\alpha+|\delta|)^{m-1}$. Using~\eqref{eq_pa_parent_probability} and Lemma~\ref{lemma:pa_attach_normaliz}, the conditional expected contribution of pairs with exactly one new clique is bounded by
    \begin{equation}\label{eq_pa_new_old_pairs}
        \begin{aligned}
            &\sum_{P\in\mathcal{K}_m(\cC_i)}\frac{m!z_P(i)}{H_i^{(m)}}\sum_{j=1}^m\sum_{L\in\mathcal{K}_m(\cC_i)}\bigl(\Phi_{i+1}(N_j,L)+\Phi_{i+1}(L,N_j)\bigr)\\
            &\leq4m\,m!(m+\delta)\Big(1+\frac{2}{m+\delta}\Big)^{2m-1}\frac{(i^\alpha+|\delta|)^{m-1}}{W_i^m}Z_i^2\leq4m\,m!(m+\delta)\Big(1+\frac{2}{m+\delta}\Big)^{2m-1}\frac{(i^\alpha+|\delta|)^{m-1}}{W_i^m}Y_i.
        \end{aligned}
    \end{equation}
    Here, the factor $4m$ in the second step accounts for the two orders of $N_j$ and $L$, the $m$ new cliques, and the factor $2$ in the normalization bound. On the other hand, for two new cliques, on $B_i$,
    \begin{equation}
        p_j(P)^2=z_P(i)\frac{p_j(P)}{w_{v_j}(i)}\leq\frac{(i^\alpha+|\delta|)^{m-1}}{m+\delta}z_P(i).
    \end{equation}
    Applying $2p_j(P)p_k(P)\leq p_j(P)^2+p_k(P)^2$ and summing over the $m^2$ ordered pairs yields
    \begin{equation}
        \label{eq_pa_new_new_pairs}
        \begin{aligned}
            \!\!\!\sum_{P\in\mathcal{K}_m(\cC_i)}\frac{m!z_P(i)}{H_i^{(m)}}\sum_{j,k=1}^m\Phi_{i+1}(N_j,N_k)&\leq2m^2m!(m+\delta+1)\Big(1+\frac{2}{m+\delta}\Big)^{2m-2}\frac{(i^\alpha+|\delta|)^{m-1}}{W_i^m}\sum_{P\in\mathcal{K}_m(\cC_i)}z_P(i)^2\\
            &\leq2m^2m!(m+\delta+1)\Big(1+\frac{2}{m+\delta}\Big)^{2m-2}\frac{(i^\alpha+|\delta|)^{m-1}}{W_i^m}Y_i.
        \end{aligned}
    \end{equation}
    Combining the contributions of pairs with two old cliques~\eqref{eq_pa_old_old_pairs}, one old and one new clique~\eqref{eq_pa_new_old_pairs}, and two new cliques~\eqref{eq_pa_new_new_pairs} gives, on the event $B_i$ and for all $i$ sufficiently large,
    \begin{equation}\label{eq_pa_Y_conditional}
        \E[Y_{i+1}\mid A_i^{(m)}]\leq\left(1+\frac{2m^2}{W_i}+\eps_i\right)Y_i,
    \end{equation}
    with
    \begin{equation}
        \eps_i\coloneq2m^3(m-1)\frac{i^\alpha+|\delta|}{W_i^2}+\frac{\kappa_{\mathrm{old}}}{W_i^2}+\kappa_{\mathrm{new}}\frac{(i^\alpha+|\delta|)^{m-1}}{W_i^m},
    \end{equation}
    where $\kappa_{\mathrm{new}}>0$ is a constant depending only on $m$ and $\delta$, and coming from \eqref{eq_pa_new_old_pairs} and \eqref{eq_pa_new_new_pairs}. As in the proof of Lemma~\ref{lem_pa_Z_upper}, $W_i=\Theta(i)$ as $i\to\infty$ and $\alpha<1$ imply
    \begin{equation}\label{eq_pa_pair_epsilon_summable}
        \sum_{i=m+1}^\infty\eps_i<\infty.
    \end{equation}
    Let $d>0$ be the fixed constant in~\eqref{eq_pa_Z_deterministic}, and by~\eqref{eq_pa_Z2_Y}, we have almost surely
    \begin{equation}
        \label{eq:pa_bound_Y_determ}
        Y_i\leq (1+1/(m+\delta))^md^2i^{2m+2}.
    \end{equation}
    Splitting the expectation over $B_i$ and $B_i^c$ therefore gives
    \begin{equation}
        \label{eq_pa_Y_recursion}
        \E[Y_{i+1}]=\E[Y_{i+1}\ind_{B_i}]+\E[Y_{i+1}\ind_{B_i^c}]\leq\left(1+\frac{2m^2}{W_i}+\eps_i\right)\E[Y_i]+r_i,
    \end{equation}
    where, using~\eqref{eq_pa_good_event}, we define
    \begin{equation}
        r_i\coloneq \left(1+\frac1{m+\delta}\right)^md^2(i+1)^{2m+2}\exp(-ci^\eta)
    \end{equation}
    for the constants $c,\eta>0$ taken from that estimate. We normalize using $a_i$ from~\eqref{eq_pa_ai_definition}. Since
    \begin{equation}
        1+\frac{2m^2}{W_i}\leq\left(1+\frac{m^2}{W_i}\right)^2,\quad a_{i+1}^2=\left(1+\frac{m^2}{W_i}\right)^2a_i^2,
    \end{equation}
    we obtain
    \begin{equation}
        \frac{\E[Y_{i+1}]}{a_{i+1}^2}\leq\left(1+\frac{\eps_i}{(1+m^2/W_i)^2}\right)\frac{\E[Y_i]}{a_i^2}+\frac{r_i}{a_{i+1}^2}.
    \end{equation}
    Both error sequences are summable by~\eqref{eq_pa_pair_epsilon_summable} and~\eqref{eq_pa_ai_asymptotic}. Choosing $N$ so that the recursion holds for every $i\geq N$, and iterating $i$ from $N$ to $n$ gives, for every $n\geq N$,
    \begin{equation}
        \frac{\E[Y_n]}{a_n^2}\leq\left(\frac{\E[Y_N]}{a_N^2}+\sum_{i=N}^\infty\frac{r_i}{a_{i+1}^2}\right)\exp\left(\sum_{i=N}^\infty\eps_i\right)<\infty.
    \end{equation}
    The expectations for indices smaller than $N$ are finite by the deterministic bound on $Y_i$ in~\eqref{eq:pa_bound_Y_determ}. Thus~\eqref{eq_pa_ai_asymptotic} implies that
    \begin{equation}
        \sup_{i\geq m+1}\frac{\E[Y_i]}{i^{2m\beta}}<\infty.
    \end{equation}
    The claim follows now from $Z_i^2\leq Y_i$, and the resulting constant depends only on $m$ and $\delta$.
\end{proof}

Next, we transfer the estimate in Lemma~\ref{lem_pa_Z_second_moment} to an upper bound on the size of the unique nontrivial chain component $C_n$ for $n\geq m+1$. A direct recursion for its second moment relates its growth to the second moment of the conditional attachment probability.

\begin{lemma}
    \label{lem_pa_C_second_moment}
    Recall $\beta$ from~\eqref{eq:def_beta}. As $n\to\infty$,
    \begin{equation}
        \E[C_n^2]=
        \begin{cases}
            O(1), & m(1-\beta)>1,\\
            O\left((\log n)^2\right), & m(1-\beta)=1,\\
            O\left(n^{2-2m(1-\beta)}\right), & m(1-\beta)<1.
        \end{cases}
    \end{equation}
\end{lemma}
\begin{proof}
    For $i\geq m+1$, set
    \begin{equation}
        I_{i+1}\coloneq\ind_{\{i+1\in\cC_{i+1}\}},\quad\lambda_{i+1}\coloneq\E[I_{i+1}\mid A_i^{(m)}]=\frac{m!Z_i}{H_i^{(m)}},
    \end{equation}
    where the last equality follows from~\eqref{eq_pa_chain_increment}. Since $0\leq\lambda_{i+1}\leq1$, splitting according to $B_i$ and $B_i^c$, and applying~\eqref{eq_pa_H_bounds} and Lemma~\ref{lem_pa_Z_second_moment} yields, for all sufficiently large $i$,
    \begin{equation}
        \E[\lambda_{i+1}^2]=\E[\lambda_{i+1}^2\ind_{B_i}]+\E[\lambda_{i+1}^2\ind_{B_i^c}]\leq\frac{4(m!)^2}{W_i^{2m}}\E[Z_i^2]+\prob(B_i^c)\leq\frac{4(m!)^2C}{(m+\delta)^{2m}}i^{-2m(1-\beta)}+\exp(-ci^\eta),
    \end{equation}
    for constants $c,C,\eta>0$ depending only on $m$ and $\delta$. In the last step, we have used $W_i\geq(m+\delta)i$ and~\eqref{eq_pa_good_event}. Note that the stretched exponential term decays faster than any negative power of $i$, and $\lambda_{i+1}\leq1$ also controls the finitely many initial indices. Consequently, the quantity
    \begin{equation}
        C_\lambda\coloneq\sup_{i\geq m+1}i^{2m(1-\beta)}\E[\lambda_{i+1}^2]
    \end{equation}
    is a finite constant. In particular, for every $i\geq m+1$,
    \begin{equation}\label{eq_pa_lambda_L2}
        \E[\lambda_{i+1}^2]\leq C_\lambda i^{-2m(1-\beta)}.
    \end{equation}

    Since $C_{i+1}=C_i+I_{i+1}$ and $I_{i+1}^2=I_{i+1}$,
    \begin{equation}
        \E[C_{i+1}^2\mid A_i^{(m)}]=C_i^2+(2C_i+1)\lambda_{i+1}.
    \end{equation}
    The bound $C_i\geq m+1$ implies $2C_i+1\leq(2+1/(m+1))C_i$. Taking expectations and applying the Cauchy--Schwarz inequality therefore gives
    \begin{equation}
        \E[C_{i+1}^2]\leq\E[C_i^2]+\left(2+\frac1{m+1}\right)\sqrt{\E[C_i^2]\E[\lambda_{i+1}^2]}.
    \end{equation}
    Completing the square and taking square roots yields
    \begin{equation}
        \sqrt{\E[C_{i+1}^2]}\leq\sqrt{\E[C_i^2]}+\left(1+\frac1{2(m+1)}\right)\sqrt{\E[\lambda_{i+1}^2]}.
    \end{equation}
    Iterating from $C_{m+1}=m+1$ and using~\eqref{eq_pa_lambda_L2}, we obtain, for every $n\geq m+1$,
    \begin{equation}\label{eq_pa_C_second_moment_bound}
        \sqrt{\E[C_n^2]}\leq m+1+\left(1+\frac1{2(m+1)}\right)\sqrt{C_\lambda}\sum_{i=m+1}^{n-1}i^{-m(1-\beta)}.
    \end{equation}
    Estimating the leading order of the sum in \eqref{eq_pa_C_second_moment_bound} depending on $m$ and $\beta$ proves the three cases.
\end{proof}

\begin{proof}[Proof of Theorem~\ref{theo:fluc_mec}\ref{theo:fluc_mec_b}]
    By Corollary~\ref{cor:size_cc}, we have $M(A_n^{(m)})\leq m!mC_n$ for all $n\geq m+1$. In particular, this implies that $\E[M(A_n^{(m)})^2]\leq(m!m)^2\E[C_n^2]$, so Lemma~\ref{lem_pa_C_second_moment} gives
    \begin{equation}
        \E[M(A_n^{(m)})^2]=
        \begin{cases}
            O(1), & m(1-\beta)>1,\\
            O\left((\log n)^2\right), & m(1-\beta)=1,\\
            O\left(n^{2-2m(1-\beta)}\right), & m(1-\beta)<1.
        \end{cases}
    \end{equation}
    For $m(1-\beta)\leq1$, Theorem~\ref{theo:exp_mec}\ref{theo:exp_mec_b} shows that these upper bounds have the order of $\E[M(A_n^{(m)})]^2$. For $m(1-\beta)>1$, the second moment is bounded and $\E[M(A_n^{(m)})]\geq(m+1)!$. Thus the ratio of the second moment to the squared expectation is bounded for all sufficiently large $n$. The finitely many initial ratios are also bounded, since $(m+1)!\leq M(A_n^{(m)})\leq m!mn$ for all $n\geq m+1$. Consequently, there exists a fixed constant $C>0$, depending only on $m$ and $\delta$, such that
    \begin{equation}\label{eq_pa_M_second_moment_mean}
        \sup_{n\geq m+1}\frac{\E[M(A_n^{(m)})^2]}{\E[M(A_n^{(m)})]^2}\leq C<\infty.
    \end{equation}
    Finally, by Markov's inequality applied to $M(A_n^{(m)})^2$, together with the Paley--Zygmund inequality, we see that, for every $x>0$ and $\theta\in(0,1)$,
    \begin{align*}
        \sup_{n\geq m+1}\prob\left(M(A_n^{(m)})\geq x\E[M(A_n^{(m)})]\right)&\leq\frac{C}{x^2},\\
        \inf_{n\geq m+1}\prob\left(M(A_n^{(m)})\geq\theta\E[M(A_n^{(m)})]\right)&\geq\frac{(1-\theta)^2}{C}>0 . 
    \end{align*}
    This concludes the proof.
\end{proof}

\textbf{Statement on AI use}

The authors used AI tools to assist with editing the manuscript, improving the clarity of the exposition, performing some of the computations in Lemmas~\ref{lem_pa_Z_upper} and~\ref{lem_pa_Z_second_moment}, and proofreading. All proof ideas in this article were developed by the authors.

\bibliographystyle{alphaurl}
\bibliography{literature}

\end{document}